\documentclass{article}
\usepackage{graphicx} 
\usepackage{placeins}
\usepackage{booktabs}
\usepackage{makecell}
\usepackage{rotating}
\usepackage{amsmath,amssymb,bm}
\usepackage{amsthm}
\usepackage{xcolor}
\usepackage{subcaption}
\newtheorem{theorem}{Theorem}[section]
\newtheorem{lemma}{Lemma}[section]
\newtheorem{proposition}{Proposition}[section]
\newtheorem{corollary}{Corollary}[section]

\theoremstyle{remark}
\newtheorem{remark}{Remark}[section]
\numberwithin{equation}{section}
\newcommand{\E}{\mathbb{E}}

\usepackage{natbib}
\usepackage{xurl}
\usepackage[colorlinks=true,linkcolor=blue,citecolor=blue,urlcolor=blue]{hyperref}
\title{Non-crossing Quantile DeepKriging for Spatial Prediction}
\author{Chuanquan Li\textsuperscript{a,b}, Yuheng Liao\textsuperscript{a}, Xiaohui Liu\textsuperscript{b}\thanks{Corresponding author. Email: liuxiaohui@jxufe.edu.cn}, Chao Ying\textsuperscript{c}\\
\textsuperscript{a}School of Statistics and Data Science,\\
Jiangxi University of Finance and Economics,\\
\textsuperscript{b}Philosophy and Social Sciences Laboratory of Data Science\\
in Finance and Economics at the Ministry of Education,\\
Jiangxi University of Finance and Economics,\\
\textsuperscript{c} School of Statistics \& Data Science, Southeast University}
\date{October 2026}

\begin{document}

\maketitle

\begin{abstract}
Spatial prediction is important in environmental monitoring, marine
navigation, and public health. In these applications, conditional
quantiles can reveal differences in predictive uncertainty across
locations that conditional means alone do not capture. We propose
non-crossing quantile DeepKriging (NCQDK) to estimate spatial
conditional quantiles jointly. Gaussian basis functions centered at
$K$-means centroids adapt the spatial representation to the sampling
design at multiple resolutions. A continuous monotone output layer
preserves quantile ordering throughout the modeled range. Under
increasing-domain sampling and suitable approximation conditions,
we establish risk consistency and derive convergence bounds for
design-averaged squared prediction error under spatial dependence.
The bounds quantify the tradeoff between spatial approximation and
estimation error. For individual features in a fixed Gaussian dictionary,
we also establish a representation advantage over one-hidden-layer
ReLU networks using raw coordinates. NCQDK achieves the lowest mean
test check loss among the five methods in the main simulations and
the bathymetric reconstruction, although empirical interval coverage
falls below the nominal level in the application.
\end{abstract}


\section{Introduction}
\label{sec:introduction}
Spatial prediction is central to environmental science, geoscience,
and public health \citep{Cressie1993,Stein1999,BanerjeeEtAl2014}.
For many decisions, the quantity of interest lies in a tail of the
predictive distribution. In marine navigation, for example, unusually
shallow water poses a hazard even where the expected depth is large.
Estimating the shallow end of the depth distribution between survey
lines requires combining irregularly spaced shipborne soundings with
satellite-derived gravity measurements
\citep{SandwellEtAl2026,NilssonEtAl2026}. The challenge is to capture
nonlinear spatial variation while allowing the spread and shape of
the conditional distribution to change across locations.

Kriging uses spatial dependence to predict responses at unsampled
locations. Approaches to large data sets include fixed-rank kriging
\citep{CressieJohannesson2008}, Gaussian predictive processes
\citep{BanerjeeEtAl2008}, and stochastic partial differential equation
approximations \citep{LindgrenEtAl2011}. Multi-resolution approximations
\citep{Katzfuss2017} and nearest-neighbor Gaussian processes
\citep{DattaEtAl2016} offer further computational savings.
\citet{HeatonEtAl2019} and \citet{KatzfussGuinness2021} compare
approaches to large-scale spatial prediction. These advances address
computational cost, but a Gaussian predictive distribution still
imposes symmetry and fixes the relative spacing of its quantiles,
even when its variance varies across space.

Neural approaches to spatial prediction include deep Gaussian
processes, spatial warping, hierarchical models, and basis-function
embeddings \citep{DamianouLawrence2013,SidenLindgren2020,ZammitMangionEtAl2022,WikleZammitMangion2023}.
Of particular relevance here is DeepKriging
\citep{ChenEtAl2024}, which represents each location by the values
of spatial basis functions at multiple resolutions. A neural network
then learns nonlinear relationships between these features, the
covariates, and the response. The separation of spatial representation
from the choice of loss makes this approach well suited to prediction
beyond the conditional mean.

Existing approaches to uncertainty quantification in this setting
include response discretization and classification \citep{ChenEtAl2024},
ensemble resampling \citep{NagEtAl2025}, and non-crossing quantile
regression for spatio-temporal forecasting \citep{NagEtAl2023}.
An important design choice is where to place the spatial basis
functions. Regular grids allocate the same density of centers to
densely and sparsely sampled regions. With compactly supported
functions, some centers may consequently have few observations
within their support. This raises the question of how to adapt the
representation to irregular sampling and how its size affects
prediction error.

Quantile regression offers a direct way to describe changes in
the conditional distribution without specifying a parametric family
\citep{KoenkerBassett1978,Koenker2005}. Nonparametric and spatial
extensions allow quantiles to vary flexibly with covariates and
location \citep{Chaudhuri1991,He1997,HallinLuYu2009,ReichEtAl2011,Reich2012,ChenTokdar2021}.
Neural networks can capture nonlinear quantile functions
\citep{Taylor2000}, but fitting each level separately can produce
crossing quantiles \citep{DetteVolgushev2008,BondellEtAl2010}.
Monotone network architectures prevent crossing by construction
\citep{ShenEtAl2021,ShenEtAl2024,ShenEtAl2025}. For spatial prediction,
a further question is how dependence among observations and the
complexity of the spatial representation jointly affect the accuracy
of the fitted quantile surfaces.

To address these questions, we propose non-crossing quantile
DeepKriging (NCQDK). Our main contributions are threefold.
\begin{itemize}
\item \textbf{Joint non-crossing quantile estimation.}
A single network estimates a baseline quantile and a positive slope
as a function of the quantile level. Integrating the slope preserves
ordering at every location, including between training levels,
while allowing the two tails to vary differently across space.
\item \textbf{Adaptive spatial embedding and representation efficiency.}
We place Gaussian basis functions at $K$-means centroids across
multiple resolutions. For individual features in a fixed dictionary,
we derive an approximation lower bound for one-hidden-layer ReLU
networks using raw coordinates and compare the two representations
at the same trainable parameter budget.
\item \textbf{Statistical guarantees under spatial dependence.}
Under increasing-domain sampling, we establish risk consistency and
derive bounds on design-averaged squared prediction error. The bounds
relate spatial dependence and the size of the embedding to the
tradeoff between approximation and estimation error.
\end{itemize}

Section~\ref{sec:methodology} introduces NCQDK, and Section~\ref{sec:theory}
establishes its theoretical properties. Section~\ref{sec:simulation}
evaluates its performance through simulations, and Section~\ref{sec:application}
applies it to seafloor topography reconstruction in the western Philippine Sea.
Section~\ref{sec:discussion} concludes the paper. All proofs are provided
in the online Supplementary Material.

\section{Methodology}
\label{sec:methodology}

\subsection{Problem formulation}
\label{sec:formulation}

Let $\mathcal{D}\subset\mathbb{R}^d$ be a $d$-dimensional spatial
domain. At each of $n$ sampling locations $\boldsymbol{s}_i\in\mathcal{D}$,
we observe a scalar response $Y(\boldsymbol{s}_i)$ and a vector of
$p$ covariates $\boldsymbol{X}(\boldsymbol{s}_i)\in\mathbb{R}^p$.
Write $\boldsymbol{X}_i=\boldsymbol{X}(\boldsymbol{s}_i)$ and
$Y_i=Y(\boldsymbol{s}_i)$, and use $\boldsymbol{x}$ for a realization
of the covariate vector. At a new location $\boldsymbol{s}$, our target is the conditional
quantile function
\begin{equation}
  q_\tau^*(\boldsymbol{s}) =
  Q_\tau\{Y(\boldsymbol{s})\mid
  \boldsymbol{X}(\boldsymbol{s}),\boldsymbol{s}\},
  \qquad \tau\in[\tau_L,\tau_U]\subset(0,1).
  \label{eq:qdk-quantile-intro}
\end{equation}
Here $Q_\tau$ denotes the conditional $\tau$-quantile, and
$\tau_L$ and $\tau_U$ are the lower and upper levels of interest.
For fixed $\tau$, this function defines a spatial surface; for fixed
$\boldsymbol{s}$, it describes how the response distribution varies
across quantile levels. For example, the median surface describes
local central tendency, whereas the difference between the 0.95 and
0.05 quantile surfaces describes local spread. We use the observed
responses to estimate these surfaces, but the target in
\eqref{eq:qdk-quantile-intro} conditions only on the covariates and
location, not on the responses at other sites.

To target a quantile rather than the conditional mean, we replace
the squared loss of DeepKriging with the check loss. For a prediction
$a$ and residual $r=Y(\boldsymbol{s})-a$, the check loss is
\begin{equation}
  \rho_\tau(r)=r\{\tau-\mathbb{I}(r<0)\},
  \label{eq:check-loss-intro}
\end{equation}
where $\mathbb{I}(\cdot)$ is the indicator function. This loss weights
underprediction by $\tau$ and overprediction by $1-\tau$.
Following \citet{KoenkerBassett1978}, we characterize the conditional
quantile in \eqref{eq:qdk-quantile-intro} as a minimizer of the
conditional expected check loss:
\[
  q_\tau^*(\boldsymbol{s})\in
  \arg\min_{a\in\mathbb{R}}
  \E\bigl[\rho_\tau\{Y(\boldsymbol{s})-a\}\mid
  \boldsymbol{X}(\boldsymbol{s}),\boldsymbol{s}\bigr].
\]

This characterization applies to one quantile level at a time.
Minimizing the empirical check loss separately at each level can
produce crossing surfaces, so that a fitted lower quantile exceeds
a fitted upper quantile at some locations
\citep{DetteVolgushev2008,BondellEtAl2010}. We therefore seek a
joint estimator $\widehat q_{\tau,n}$ of $q_\tau^*$ based on $n$
observations, satisfying
\[
  \widehat q_{\tau_1,n}(\boldsymbol{s})
  \le \widehat q_{\tau_2,n}(\boldsymbol{s})
  \quad \text{for all } \boldsymbol{s}\in\mathcal D
  \text{ and } \tau_L\le\tau_1<\tau_2\le\tau_U.
\]
The challenge is to preserve this ordering even at unsampled locations
and between training levels while allowing the spacing between quantiles
to vary across space.

\subsection{Non-crossing quantile DeepKriging}
\label{sec:architecture}
\label{sec:joint-estimation}

We propose non-crossing quantile DeepKriging (NCQDK), which extends
DeepKriging \citep{ChenEtAl2024} from conditional mean prediction to
joint estimation of spatial conditional quantiles. A monotone output
layer ensures that the estimated quantiles remain ordered at every
location.

To capture how these quantiles vary across locations, NCQDK uses
spatial basis functions to represent both broad trends and local
variation. Let $\boldsymbol{\varphi}(\boldsymbol{s})\in\mathbb{R}^B$ collect the
values of $B$ such functions at location $\boldsymbol{s}$. We combine
these features with the covariates and spatial coordinates to form
the $(p+d+B)$-dimensional input vector
\begin{equation}
  \boldsymbol{z}(\boldsymbol{s}) =
  [\boldsymbol{X}(\boldsymbol{s})^{\mathsf T},\,
  \boldsymbol{s}^{\mathsf T},\,\boldsymbol{\varphi}(\boldsymbol{s})^{\mathsf T}]^{\mathsf T}.
  \label{eq:embedded-input-intro}
\end{equation}

\begin{figure}[t!]
  \centering
  \includegraphics[width=0.95\textwidth]{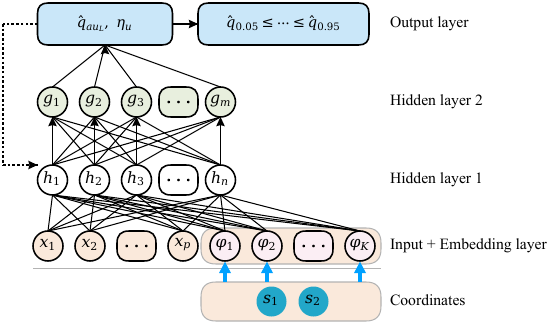}
  \caption{NCQDK architecture. The shared ReLU layers
  feed the baseline and level-dependent branches. The dashed loop
  shows joint training with the mean check loss in
  \eqref{eq:joint-objective}.}
  \label{fig:architecture}
\end{figure}

As shown in Fig.~\ref{fig:architecture}, two fully connected layers
transform this input, denoted by $\boldsymbol{z}=\boldsymbol{z}(\boldsymbol{s})$,
into a representation shared across quantile levels:
\[
  \boldsymbol{h}_1=\operatorname{ReLU}(\boldsymbol{W}_1\boldsymbol{z}+\boldsymbol{b}_1),
  \qquad
  \boldsymbol{h}_2=\operatorname{ReLU}(\boldsymbol{W}_2\boldsymbol{h}_1+\boldsymbol{b}_2),
\]
where $\boldsymbol{h}_j$ is the hidden representation at layer
$j=1,2$, $\boldsymbol{W}_j$ and $\boldsymbol{b}_j$ are its weight matrix and bias vector,
and $\operatorname{ReLU}(t)=\max(0,t)$ acts componentwise. A linear output
$q_{\tau_L}(\boldsymbol{z})=\boldsymbol{w}_{\mathrm{out}}^{\mathsf T}\boldsymbol{h}_2+b_{\mathrm{out}}$
sets the lowest modeled quantile, with weight vector $\boldsymbol{w}_{\mathrm{out}}$ and
scalar bias $b_{\mathrm{out}}$. For $u\in I=[\tau_L,\tau_U]$, a second branch takes
$(\boldsymbol{h}_2,u)$ as input and returns a scalar
$\eta_u(\boldsymbol{z})$ that determines the log slope of the
quantile function at level $u$. Following \citet{ShenEtAl2024},
we model the target $q_\tau^*(\boldsymbol{s})$ by the network
output $q_\tau(\boldsymbol{z})$ obtained by integration:
\begin{equation}
  q_\tau\{\boldsymbol{z}(\boldsymbol{s})\} =
  q_{\tau_L}\{\boldsymbol{z}(\boldsymbol{s})\}
  + \int_{\tau_L}^{\tau}
  \exp\bigl[\eta_u\{\boldsymbol{z}(\boldsymbol{s})\}\bigr]\,du.
  \label{eq:nq-head}
\end{equation}
This construction separates the location of the baseline from the
spacing of the quantiles. For any $\tau_a<\tau_b$ in the modeled range,
\[
 q_{\tau_b}(\boldsymbol{z})-q_{\tau_a}(\boldsymbol{z})
 =\int_{\tau_a}^{\tau_b}\exp\{\eta_u(\boldsymbol{z})\}\,du>0.
\]
The fitted surfaces thus remain ordered without a crossing penalty
or post-hoc rearrangement. Because the slope depends on both the
site and the level, two sites with similar medians can have very
different upper tails. In particular, the network can widen the
upper half of a prediction interval without imposing the same change
on the lower half.

We evaluate the integral on a common grid of $U$ quadrature nodes
$\tau_L=u_1<\cdots<u_U=\tau_U$. Denote the maximum spacing by
$h_{U,n}=\max_{j<U}(u_{j+1}-u_j)$, allowing the grid to depend on $n$.
Writing
$\dot q_j=\exp\{\eta_{u_j}(\boldsymbol{z})\}$, the trapezoidal rule
starts at the baseline and accumulates increments
\[
  \Delta_j^{\mathrm{quad}}=(u_{j+1}-u_j)(\dot q_j+\dot q_{j+1})/2,
  \qquad j=1,\ldots,U-1.
\]
Each increment is positive, so numerical integration preserves the
ordering at the grid points. Integrating the linear interpolant of
the positive slopes over a partial grid interval also gives an
ordered prediction at any intermediate level.

To fit the network, we distinguish the $U$ quadrature nodes used
to evaluate the integral from the $K$ training levels
$\tau_L=\tau_1<\cdots<\tau_K=\tau_U$ at which the fit is
assessed. The two grids need not coincide. We write $K=K_n$ when
the number of training levels varies with sample size.
For a predictor $f$ at level
$\tau$, the empirical check loss is
\begin{equation}
  \widehat R_{n,\tau}(f)=\frac{1}{n}\sum_{i=1}^n
  \rho_\tau\bigl[Y(\boldsymbol{s}_i)-
  f\{\boldsymbol{z}(\boldsymbol{s}_i)\}\bigr].
  \label{eq:qdk-objective-intro}
\end{equation}
Let $f_{\boldsymbol{\theta},k}$ denote the output of \eqref{eq:nq-head} at
$\tau_k$, where $\boldsymbol{\theta}$ collects the trainable parameters of
the shared layers and both output branches. We use Adam to minimize
the average loss across levels \citep{ShenEtAl2025},
\begin{equation}
  \widehat L_n(\boldsymbol{\theta})=\frac{1}{K}\sum_{k=1}^K
  \widehat R_{n,\tau_k}(f_{\boldsymbol{\theta},k})
  =\frac{1}{nK}\sum_{i=1}^n\sum_{k=1}^K
  \rho_{\tau_k}\bigl[Y(\boldsymbol{s}_i)-
  f_{\boldsymbol{\theta},k}\{\boldsymbol{z}(\boldsymbol{s}_i)\}\bigr].
  \label{eq:joint-objective}
\end{equation}
All levels share the same spatial representation, but each contributes
a distinct check loss to the objective. The basis centers and bandwidth
remain fixed throughout training.

Let $\widehat{\boldsymbol{\theta}}_n$ denote the parameter estimate returned by Adam.
At a new location $\boldsymbol{s}_0$, we evaluate the embedding
using the stored centers and bandwidth. A single forward pass
then yields $\widehat q_{\tau_k,n}(\boldsymbol{s}_0)=
f_{\widehat{\boldsymbol{\theta}}_n,k}\{\boldsymbol{z}(\boldsymbol{s}_0)\}$ for all
$K$ levels. With the basis, network, and grid sizes fixed, each training
epoch costs $O(n)$ after basis construction, and prediction at one
location takes $O(1)$ time.

Let $\alpha\in(0,1)$ denote the nominal miscoverage probability.
If both $\alpha/2$ and $1-\alpha/2$ lie in the modeled range, the
central prediction interval with nominal coverage $1-\alpha$ is
\[
  \bigl[\widehat q_{\alpha/2,n}(\boldsymbol{s}_0),\,
        \widehat q_{1-\alpha/2,n}(\boldsymbol{s}_0)\bigr].
\]
The monotone output layer guarantees that the interval endpoints are
ordered at every location.

\begin{remark}\label{rem:gauss}
If the predictive distribution at $\boldsymbol{s}_0$ given the
training data $\mathcal I$ is Gaussian with kriging mean
$\mu_K(\boldsymbol{s}_0)$ and variance $\sigma_K^2(\boldsymbol{s}_0)$,
its $\tau$-quantile is \citep[Ch.~2]{Koenker2005}
\begin{equation}
 Q_\tau\{Y(\boldsymbol{s}_0)\mid\mathcal I\}
 =\mu_K(\boldsymbol{s}_0)+\sigma_K(\boldsymbol{s}_0)\Phi^{-1}(\tau),
 \label{eq:gauss-quantile}
\end{equation}
where $\Phi$ is the standard normal distribution function.
For any fixed pair of levels, Gaussian quantile spacing is proportional
to $\sigma_K$. In contrast, the level-dependent slope in
\eqref{eq:nq-head} allows the lower and upper tails to vary differently
across space. This comparison concerns the shape of the quantile
functions, which condition on different information.
\end{remark}

\subsection{Adaptive multi-resolution spatial embedding}
\label{sec:embedding}

To capture spatial variation in both the baseline and the slope,
NCQDK uses a shared spatial embedding $\boldsymbol{\varphi}(\boldsymbol{s})$.
The original DeepKriging model constructs this embedding by
evaluating Wendland basis
functions centered on a sequence of increasingly fine regular grids
and combining their values across resolutions \citep{ChenEtAl2024,NychkaEtAl2015}.
These grids, however, allocate the same density of centers to sparsely
and densely sampled regions. To adapt the representation to irregular
sampling, NCQDK retains the multi-resolution structure but uses Gaussian
radial basis functions centered at $K$-means centroids of the training
locations.

At each of $L_{\mathrm{res}}$ resolutions $l=1,\ldots,L_{\mathrm{res}}$, we apply $K$-means to the training locations
with a prescribed number $B_l$ of centers. Specifically, we seek
centers $\boldsymbol{c}_1^{(l)},\ldots,\boldsymbol{c}_{B_l}^{(l)}\in\mathbb{R}^d$ that minimize
\[
  \sum_{i=1}^n \min_{1\le j\le B_l}
  \|\boldsymbol{s}_i-\boldsymbol{c}_j^{(l)}\|^2,
\]
where $\|\cdot\|$ denotes the Euclidean norm. Since each observation contributes to this criterion, densely sampled
regions tend to receive more centers. The placement depends on the
locations alone, not on the responses. We then map a location
$\boldsymbol{s}$ to its Gaussian basis values
\begin{equation}
  \varphi_j^{(l)}(\boldsymbol{s}) =
  \exp\left(-\frac{\|\boldsymbol{s}-\boldsymbol{c}_j^{(l)}\|^2}{2\ell^2}\right),
  \qquad j=1,\ldots,B_l.
  \label{eq:rbf-bandwidth}
\end{equation}
The bandwidth $\ell>0$ controls how rapidly each feature decays with
distance from its center. Nearby locations therefore have similar
values for many of the same features. We vary the resolution by
increasing $B_l$ while keeping $\ell$ fixed across levels. A coarse
set of centers captures broad spatial contrasts, whereas a denser
set allows the network to distinguish locations within a region.

Pooling centers across resolutions gives $\boldsymbol{c}_1,\ldots,\boldsymbol{c}_B$.
We index the corresponding basis functions in the same order as
$\varphi_1,\ldots,\varphi_B$ and stack them into the embedding
\begin{equation}
  \boldsymbol{\varphi}(\boldsymbol{s}) =
  \{\varphi_1(\boldsymbol{s}),\ldots,\varphi_B(\boldsymbol{s})\}^{\mathsf T},
  \qquad B=\sum_{l=1}^{L_{\mathrm{res}}} B_l.
  \label{eq:spatial-basis-intro}
\end{equation}

The resulting embedding adapts the density of centers to the sampling
pattern at each resolution. Both the baseline and the slope use these
features, so spatial variation in quantile spacing need not follow
the same pattern as variation in the baseline.

\section{Theory}
\label{sec:theory}

\subsection{Design-averaged risk and the statistical target}
\label{sec:da-risk}
We consider a sequence of fixed designs in physical regions
$\mathcal D_n\subset\mathbb R^d$ with fixed $d$. Dependence is measured
in physical distances. For network evaluation only, let $T_n$ be a
deterministic injective affine rescaling into a fixed compact set
$\Omega$. Write $\boldsymbol{t}=T_n(\boldsymbol{s})$ and
$\boldsymbol{z}_n(\boldsymbol{x},\boldsymbol{s})=(\boldsymbol{x}^{\mathsf T},\boldsymbol{t}^{\mathsf T},\boldsymbol{\varphi}_n(\boldsymbol{t})^{\mathsf T})^{\mathsf T}$
for the input in \eqref{eq:embedded-input-intro}, with $B=B_n$ basis
functions constructed on the rescaled design. The centers and all
architecture choices are fixed given the design, without using
responses or covariates. We suppress the index $n$ on the design,
laws, parameter class, and input map when unambiguous.

Define
$R_\tau(a\mid \boldsymbol{x},\boldsymbol{s}_i)=
\E[\rho_\tau(Y_i-a)\mid \boldsymbol{X}_i=\boldsymbol{x}]$ using a regular conditional law.
Conditional statements apply for almost every $\boldsymbol{x}$ under the site
marginal unless an extension is specified. Throughout this section,
$\boldsymbol{z}(\boldsymbol{s})$ denotes $\boldsymbol{z}_n(\boldsymbol{X}(\boldsymbol{s}),\boldsymbol{s})$.
Write $f(\boldsymbol{x},\boldsymbol{s})$ for
$f\{\boldsymbol{z}_n(\boldsymbol{x},\boldsymbol{s})\}$ and $q_\tau^*(\boldsymbol{x},\boldsymbol{s})$ for the corresponding conditional
quantile of the response. The population
counterpart of the per-level empirical check loss
\eqref{eq:qdk-objective-intro} at location $\boldsymbol{s}_{i}$ is
\begin{equation}
R_{\tau,i}(f)
=
\E\bigl[\rho_{\tau}\{Y(\boldsymbol{s}_{i})
-f\{\boldsymbol{z}(\boldsymbol{s}_{i})\}\}\bigr],
\qquad
R_{\tau}(f)
=
\frac{1}{n}\sum_{i=1}^{n}R_{\tau,i}(f).
\label{eq:pop-risk}
\end{equation}
For a vector of predictors $\boldsymbol{f}=(f_1,\ldots,f_K)^{\mathsf T}$
with finite risks, define the empirical centering term and its mean by
\[
 \widehat c_n=\frac{1}{nK}\sum_{i=1}^n\sum_{k=1}^K\rho_{\tau_k}(Y_i),
 \qquad c_n=\E\widehat c_n .
\]
The centered joint risk is
$J_n(\boldsymbol{f})=K^{-1}\sum_{k=1}^K R_{\tau_k}(f_k)-c_n$.
For the network outputs
$\boldsymbol{f}_{\boldsymbol{\theta}}=(f_{\boldsymbol{\theta},1},\ldots,
f_{\boldsymbol{\theta},K})^{\mathsf T}$, write
$J_n(\boldsymbol{\theta})$ for $J_n(\boldsymbol{f}_{\boldsymbol{\theta}})$.
With $\widehat j_i$ denoting the centered loss at site $i$, we have
\begin{equation}
J_{n}(\boldsymbol{\theta})
=
\frac{1}{n}\sum_{i=1}^{n}
\E\,\widehat j_{i}(\boldsymbol{\theta})
=
\frac{1}{K}\sum_{k=1}^{K}
R_{\tau_{k}}(f_{\boldsymbol{\theta},k})
-
c_{n},
\label{eq:joint-risk}
\end{equation}
with per-observation loss
\[
\widehat j_{i}(\boldsymbol{\theta})
=
\frac{1}{K}\sum_{k=1}^{K}
\Bigl[
\rho_{\tau_{k}}\bigl[Y(\boldsymbol{s}_{i})
-f_{\boldsymbol{\theta},k}\{\boldsymbol{z}(\boldsymbol{s}_{i})\}\bigr]
-
\rho_{\tau_{k}}\{Y(\boldsymbol{s}_{i})\}
\Bigr].
\]
Thus the centered empirical risk is related to \eqref{eq:joint-objective} by
\[
 \widehat J_n(\boldsymbol{\theta})
 =n^{-1}\sum_{i=1}^n\widehat j_i(\boldsymbol{\theta})
 =\widehat L_n(\boldsymbol{\theta})-\widehat c_n .
\]
Since the subtracted terms do not
depend on $\boldsymbol{\theta}$, centering leaves both the empirical minimizer
and the excess risk unchanged. The check loss satisfies the
Lipschitz bound
\begin{equation}
  |\rho_\tau(u)-\rho_\tau(v)|
  \le \max\{\tau,1-\tau\}|u-v|\le |u-v|,
  \qquad u,v\in\mathbb R.
  \label{eq:lip-rep}
\end{equation}
Thus, if the network outputs are uniformly bounded in absolute value
by $M$, the centered loss satisfies
\[
  |\widehat j_i(\boldsymbol{\theta})|\le \max(\tau_K,1-\tau_1)M,
\]
without requiring the responses to be bounded.

At each level $\tau$, the conditional quantile surface $q_\tau^*$
minimizes the risk $R_{\tau,i}$ at every design location and hence
also the design-averaged risk $R_\tau$. Since conditional quantiles
are ordered, the vector
$\boldsymbol{q}^*=(q_{\tau_1}^*,\ldots,q_{\tau_K}^*)^{\mathsf T}$ minimizes
$J_n$ over all measurable ordered $K$-tuples. When the conditional
density is positive in a neighborhood of each target quantile,
the quantiles are strictly ordered and the minimizer is unique
up to sets of probability zero at each design location.

To account for the randomness of the covariates, squared prediction error is
measured by the \emph{design-averaged squared norm}, which integrates
the covariate out through its marginal distribution at each fixed
design location: for a level-$\tau$ function $f$, writing
$q_{\tau}^{*}(\cdot,\boldsymbol{s}_{i})$ for the conditional quantile
function of $Y(\boldsymbol{s}_{i})$ given the covariate,
\[
\|f-q_{\tau}^{*}\|_{n,\tau}^{2}
=
\frac{1}{n}\sum_{i=1}^{n}
\E_{\boldsymbol{X}'_i}
\Bigl[
\bigl\{f(\boldsymbol{X}'_i,\boldsymbol{s}_i)
-q_{\tau}^{*}(\boldsymbol{X}'_i,\boldsymbol{s}_i)\bigr\}^{2}
\Bigr],
\]
where $\boldsymbol{X}'_i$ is a fresh draw from the marginal law of
$\boldsymbol{X}_i$, independent of the training sample.
All population risks
and norms of fitted functions are evaluated with the fit held fixed,
not by conditioning the response law on the training sample. The
joint version over the $K$ levels is
$\|\boldsymbol{f}-\boldsymbol{q}^{*}\|_{n}^{2}
=\frac{1}{K}\sum_{k=1}^{K}\|f_{k}-q_{\tau_{k}}^{*}\|_{n,\tau_{k}}^{2}$.
The bridge between the joint objective and the individual levels, used
repeatedly below, is the elementary inequality
\begin{equation}
0
\;\le\;
R_{\tau_{k}}(f_{\boldsymbol{\theta},k})-R_{\tau_{k}}(q_{\tau_{k}}^{*})
\;\le\;
\sum_{j=1}^{K}
\bigl\{R_{\tau_{j}}(f_{\boldsymbol{\theta},j})-R_{\tau_{j}}(q_{\tau_{j}}^{*})\bigr\}
=
K\,\bigl\{J_{n}(\boldsymbol{\theta})-J_{n}(\boldsymbol{q}^{*})\bigr\},
\label{eq:excess-key}
\end{equation}
valid for every $\boldsymbol{\theta}$ and every level $k$, because each summand on
the right is nonnegative. This is the point at which the joint training
enters the analysis: the network is trained on the empirical counterpart of \eqref{eq:joint-risk}, and \eqref{eq:excess-key} converts the average
excess risk into a per-level bound.

\begin{remark}
\label{rem:target}
The design-averaged risk in \eqref{eq:joint-risk} allows the expected
loss to vary across fixed sampling locations. The consistency and
convergence results below concern quantiles conditional on the
covariates and spatial location. They do not establish consistency
for predictive quantiles that additionally condition on the observed
training data, nor do design averages guarantee accuracy at an
unsampled site.
\end{remark}

Let $\Theta=\Theta_n\subset\mathbb R^{p_n}$ be the admissible parameter
space, where $p_n$ is the dimension of the trainable parameter vector.
Write $\widehat{\boldsymbol{\theta}}_n\in\Theta_n$ for any measurable
fit, including an Adam iterate if it belongs to the class.
Since Adam need not attain the global
minimum, we measure the optimization error by
\begin{equation}
  E_n=\widehat J_n(\widehat{\boldsymbol{\theta}}_n)
  -\inf_{\boldsymbol{\theta}\in\Theta}\widehat J_n(\boldsymbol{\theta})\ge 0.
  \label{eq:optimization-gap}
\end{equation}
Under exact minimization, $E_n=0$.

\subsection{Risk consistency}

We first specify the conditions on the spatial process, the sampling
design and the fitted network. Unless stated otherwise, constants
in the assumptions are independent of $n$ and the training levels. To describe spatial dependence, we use
two mixing coefficients that control covariance and block coupling,
respectively.

For finite sets $U,V\subset\mathbb{R}^{d}$ write
$\mathcal{F}(U)=\sigma\{Y(\boldsymbol{s}),
\boldsymbol{X}(\boldsymbol{s}):
\boldsymbol{s}\in U\}$ and define the strong mixing coefficient
$\alpha(U,V)=\sup_{A\in\mathcal{F}(U),\,B\in\mathcal{F}(V)}
|\Pr(A\cap B)-\Pr(A)\Pr(B)|$, the absolute regularity coefficient
$\beta(U,V)=\sup\frac{1}{2}\sum_{i,j}|\Pr(A_{i}\cap B_{j})
-\Pr(A_{i})\Pr(B_{j})|$ with the supremum over finite
$\mathcal{F}(U)$-measurable partitions $\{A_{i}\}$ and
$\mathcal{F}(V)$-measurable partitions $\{B_{j}\}$, the spatial
coefficients
$\alpha_{k,l}(r)=\sup\{\alpha(U,V):|U|\le k,\ |V|\le l,\
d(U,V)\ge r\}$ and
$\beta_{k,l}(r)=\sup\{\beta(U,V):|U|\le k,\ |V|\le l,\
d(U,V)\ge r\}$ with
$d(U,V)=\min_{\boldsymbol{s}\in U,\boldsymbol{t}\in V}
\|\boldsymbol{s}-\boldsymbol{t}\|$, as in
\citet[Def.~1]{JenishPrucha2009}. The two-set partitions
generated by events give $2\alpha(U,V)\le\beta(U,V)$.

\begin{enumerate}
\item[(A1)] Uniformly in $n$, the joint field of responses and covariates
satisfies $\beta_{k,l}(r)\le C_\beta kl\exp(-c_\beta r)$ for all
$k,l\ge1$ and $r\ge0$, with fixed $C_\beta,c_\beta>0$.
In particular, $\alpha_{1,1}(r)\le (C_\beta/2)\exp(-c_\beta r)$.
Stationarity is not required.
The observation locations
$\boldsymbol{s}_{1},\ldots,\boldsymbol{s}_{n}$ form an
\emph{increasing-domain} design: they lie in a region
$\mathcal{D}_{n}\subseteq\mathcal{D}$ of Lebesgue measure
$|\mathcal{D}_{n}|\asymp n$, with minimum separation
$\min_{i\ne j}\|\boldsymbol{s}_{i}-\boldsymbol{s}_{j}\|\ge\rho_{\min}>0$, which implies uniformly bounded local point counts.
\item[(A2)] $\E|Y_i|<\infty$ at every design site for each $n$.
This ensures finite uncentered risks for bounded predictors;
concentration uses only the bounded centered loss.
\item[(A3)] For each $n$, $\Theta=\Theta_n\subset\mathbb R^{p_n}$
is a nonempty compact parameter set for a deterministic feedforward
ReLU network with affine baseline and log-slope outputs, as in
Section~\ref{sec:architecture}. The integration grid (when used) and the
training grid are deterministic, with fixed endpoints
$0<\tau_L=\tau_1<\tau_K=\tau_U<1$.
\item[(A4)] The covariates take values in a fixed compact set
$\mathcal X$. On the compact input domain
$\mathcal X_{\varphi,n}=\{(\boldsymbol{x},\boldsymbol{t},\boldsymbol{\varphi}_n(\boldsymbol{t})):\boldsymbol{x}\in\mathcal X,\boldsymbol{t}\in\Omega\}$
(with concatenation understood), assume
\[
 \sup_{\boldsymbol{\theta}\in\Theta_n,\,\boldsymbol{z}\in\mathcal X_{\varphi,n},\,k}
 |f_{\boldsymbol{\theta},k}(\boldsymbol{z})|\le M,\qquad
 \max_{i,k}\operatorname*{ess\,sup}_{\boldsymbol{x}}|q_{\tau_k}^*(\boldsymbol{x},\boldsymbol{s}_i)|
 \le M_q,
\]
with fixed positive bounds. The input norm may grow with $B_n$.
These are restrictions on the theoretical classes, not consequences
of fitting an unconstrained network.
\item[(A5)] The conditional density
$f_{Y(\boldsymbol{s})\mid\boldsymbol{X}(\boldsymbol{s}),\boldsymbol{s}}$
exists, and there are constants $\delta_{0}>0$ and
$0<c_{0}\le\bar C<\infty$ such that
\[
c_{0}
\;\le\;
f_{Y(\boldsymbol{s})\mid\boldsymbol{X}(\boldsymbol{s}),\boldsymbol{s}}
\bigl(y\mid\boldsymbol{x},\boldsymbol{s}\bigr)
\;\le\;
\bar C
\]
uniformly in $n$, at every training level $\tau$ and design site
$\boldsymbol{s}$, for almost every $\boldsymbol{x}$ and all $y$ with
$|y-q_{\tau}^{*}(\boldsymbol{x},\boldsymbol{s})|\le\delta_{0}$.
\item[(A6)] The optimization gap in \eqref{eq:optimization-gap} satisfies
\begin{equation}
  E_n
  =O_p\Bigl(\sqrt{\mathcal{C}_n\log n/n_{\mathrm{eff}}}\Bigr),
  \label{eq:optim-assump}
\end{equation}
where $\mathcal{C}_n$ and $n_{\mathrm{eff}}$ are the complexity measure
and dependence-adjusted sample size defined below.
\end{enumerate}

Conditions (A1)--(A2) specify the sampling design, spatial dependence,
and response moments for a potentially nonstationary random field
\citep{JenishPrucha2009}. Minimum separation limits the number of
sites in each spatial block. Conditions (A3)--(A4) restrict the
network class through parameter and output bounds, as in related
analyses of neural network regression
\citep{SchmidtHieber2020,PadillaTanseyChen2022}. The density bounds
in (A5) provide the local curvature needed to relate excess check
risk to squared prediction error \citep{Knight1998,Koenker2005}.
Following \citet{SchmidtHieber2020}, we distinguish optimization
error from statistical error. Condition (A6) assumes that the former
is no larger in order than the latter; it does not guarantee
convergence of Adam.

We separate the three sources of excess risk before examining how
spatial dependence affects estimation.

\begin{theorem}\label{thm:oracle}
For any nonempty class with finite risks and $S_n<\infty$, write
$\mathcal{A}_{n}=\inf_{\boldsymbol{\theta}\in\Theta}\{
J_{n}(\boldsymbol{\theta})-J_{n}(\boldsymbol{q}^{*})\}$
for the approximation error,
$S_{n}=\sup_{\boldsymbol{\theta}\in\Theta}|\widehat J_{n}(\boldsymbol{\theta})-J_{n}(\boldsymbol{\theta})|$
for the uniform estimation error, and let $E_n$ be the optimization
error in \eqref{eq:optimization-gap}. Then
\[
J_{n}(\widehat{\boldsymbol{\theta}}_{n})-J_{n}(\boldsymbol{q}^{*})
\;\le\;
\mathcal{A}_{n}+2S_{n}+E_{n}.
\]
\end{theorem}

The approximation error $\mathcal{A}_n$ depends on the network class, while
(A6) controls $E_n$. It remains to bound $S_n$ uniformly over that
class. We first control the deviation at a fixed parameter value
by partitioning the sampling region into spatial blocks.

The next two lemmas allow any deterministic sequence of finite
training grids $K=K_n\ge2$, with all bounds uniform in $n$. Define the
spatial dependence weights and effective sample size by
\[
 \omega_{ii}=1,\qquad
 \omega_{ij}=4\alpha_{1,1}(\|\boldsymbol{s}_i-\boldsymbol{s}_j\|)\ (i\ne j),
 \qquad n_{\mathrm{eff}}=\frac{n^2}{\sum_{i,j=1}^n \omega_{ij}}.
\]
By minimum separation, the number of sites in a shell of radii
$[r,r+1)$ about any site is at most $C_{\mathrm{pack}}'(1+r)^{d-1}$, by packing
disjoint balls of radius $\rho_{\min}/2$ in the enlarged shell. Hence (A1)
gives $\sup_i\sum_j \omega_{ij}\le 1+C\sum_{r=0}^\infty
(1+r)^{d-1}e^{-c_\beta r}<\infty$, so $n_{\mathrm{eff}}\asymp n$.

Write $\|h\|_{\infty,A}=\sup_{a\in A}|h(a)|$, omitting $A$ when
the domain is clear. For network outputs the domain is
$\mathcal X_{\varphi,n}$. Let $W_n\ge\max(1,p_n)$ be a deterministic upper bound on the number of
trainable parameters, including biases. For $L$ shared hidden layers
of maximum width $H$, one may take
\[
 W_n=(p+d+B+1)H+(L-1)(H+1)H+(H+1)+p_{\eta,n},
\]
where $H+1$ accounts for the baseline and $p_{\eta,n}$ counts the
additional parameters of the level-dependent branch. Evaluating that
branch at multiple levels does not replicate its parameters.
Set $R_n=\sup_{\boldsymbol{\theta}\in\Theta}\|\boldsymbol{\theta}\|_2$ and
$\mathcal C_n=W_n\{1+\log(1+2R_nL_{q,n})\}$, where $L_{q,n}$ bounds the Lipschitz constant of the quantile
outputs in the parameters, uniformly over inputs and training levels.
With $D_n$ the maximum number of affine layers along either branch,
one admissible choice is
\[
 L_{q,n}=(1+4M)D_n H_{0,n}(1+R_n)^{D_n-1},\\
 H_{0,n}=2+\sup_{\boldsymbol{z}\in\mathcal X_{\varphi,n}}\|\boldsymbol{z}\|_2=O(1+\sqrt{B_n}).
\]
The last bound uses $0\le\varphi_{n,j}\le1$.

\begin{lemma}\label{lem:spatial-bern}
Under (A1), (A3) and (A4), for all sufficiently large $n$, every fixed
$\boldsymbol{\theta}\in\Theta$ and every $t>0$,
\begin{equation}
\Pr\Bigl\{
\bigl|\widehat J_{n}(\boldsymbol{\theta})-J_{n}(\boldsymbol{\theta})\bigr|>t
\Bigr\}
\;\le\;
2^{d+1}\exp\Bigl\{
-\frac{c_{1}\,n_{\mathrm{eff}}\,t^{2}}
{\bar b^{2}+P\,\bar b\,t}
\Bigr\}
+
C_\beta n^{-2},
\label{eq:spatial-bern}
\end{equation}
where $\bar b=\max(\tau_K,1-\tau_1)M$,
$R_b=(4/c_\beta)\log n$, and $P=C_{\mathrm{pack}} R_b^d$ bounds the number
of sites in a cube of side $R_b$. The constants $C_{\mathrm{pack}},c_1>0$
depend only on $d$ and the separation bound.
\end{lemma}

A checkerboard partition separates the blocks within each group
\citep{Tran1990,Doukhan1994}. Coupling the observation vectors
before evaluating the losses makes the coupling event common to
all parameters. Thus only the exponential term in
\eqref{eq:spatial-bern} incurs a covering-number factor.

\begin{lemma}\label{lem:ulln}
Under (A1)--(A4), for fixed or growing $K_n$, if
\[
 \mathcal C_n\log^{2d+1}n=o(n),
\]
then
\begin{equation}
\sup_{\boldsymbol{\theta}\in\Theta}
\bigl|\widehat J_{n}(\boldsymbol{\theta})-J_{n}(\boldsymbol{\theta})\bigr|
=
O_{p}\Bigl(\sqrt{\mathcal{C}_{n}\log n/n_{\mathrm{eff}}}\Bigr),
\label{eq:ulln}
\end{equation}
with no additional factor for the number of levels. The bound uses
\[
 d_\infty(\boldsymbol{\theta},\boldsymbol{\theta}')=
 \max_{1\le k\le K}\|f_{\boldsymbol{\theta},k}-f_{\boldsymbol{\theta}',k}\|_\infty
 \le L_{q,n}\|\boldsymbol{\theta}-\boldsymbol{\theta}'\|_2
 \quad(\boldsymbol{\theta},\boldsymbol{\theta}'\in\Theta).
\]
Let $N(\varepsilon,\Theta,d_\infty)$ be the minimum number of
balls of radius $\varepsilon$ centered in $\Theta$ that cover
$\Theta$ under the pseudometric $d_\infty$. For every $\varepsilon>0$,
\[
 \log N(\varepsilon,\Theta,d_\infty)
 \le W_n\log(1+2R_nL_{q,n}/\varepsilon).
\]
\end{lemma}

Set $r_n=\sqrt{\mathcal C_n\log n/n_{\mathrm{eff}}}$ for the
estimation rate in \eqref{eq:ulln}.
Combining Theorem~\ref{thm:oracle} with Lemma~\ref{lem:ulln} and
(A6) gives consistency relative to the best predictor in the network
class. If the approximation error also vanishes, the fitted risk
converges to the optimal risk at each of the fixed $K$ levels.

\begin{corollary}\label{thm:consist}
For fixed $K$, under (A1)--(A6) and the growth condition of
Lemma~\ref{lem:ulln},
\[
J_{n}(\widehat{\boldsymbol{\theta}}_{n})
-
\inf_{\boldsymbol{\theta}\in\Theta}J_{n}(\boldsymbol{\theta})
\xrightarrow{p}0.
\]
If in addition the joint approximation error vanishes, then
\begin{equation}
J_{n}(\widehat{\boldsymbol{\theta}}_{n})
-
J_{n}(\boldsymbol{q}^{*})
\xrightarrow{p}0,
\label{eq:risk-consist}
\end{equation}
and by \eqref{eq:excess-key} each fitted surface is risk-consistent
level by level:
\begin{equation}
R_{\tau_{k}}(\widehat q_{\tau_{k},n})
-
R_{\tau_{k}}(q_{\tau_{k}}^{*})
\xrightarrow{p}0,
\qquad
k=1,\ldots,K.
\label{eq:risk-consist-k}
\end{equation}
\end{corollary}

\subsection{Consistency in the design-averaged squared norm}

Corollary~\ref{thm:consist} controls the expected check loss rather
than the distance between the fitted and target quantile surfaces.
Although the check loss is piecewise linear, averaging over the
conditional response distribution yields a risk with local quadratic
curvature under (A5). Convexity extends the resulting lower bound
beyond the neighborhood of the target quantile.

\begin{lemma}\label{lem:curv}
Under (A2) and (A5), for every level $k$, every design location
$\boldsymbol{s}_{i}$, almost every covariate value $\boldsymbol{x}$, and every $q$,
\[
R_{\tau_{k}}(q\mid \boldsymbol{x},\boldsymbol{s}_{i})
-R_{\tau_{k}}\{q_{\tau_{k}}^{*}(\boldsymbol{x},\boldsymbol{s}_{i})\mid
\boldsymbol{x},\boldsymbol{s}_{i}\}
\]
\[
\;\ge\;
\frac{c_{0}}{2}\,
\min\Bigl[
\{q-q_{\tau_{k}}^{*}(\boldsymbol{x},\boldsymbol{s}_{i})\}^{2},
\delta_{0}\,\bigl|q-q_{\tau_{k}}^{*}(\boldsymbol{x},\boldsymbol{s}_{i})\bigr|
\Bigr].
\]
\end{lemma}

By (A4), the absolute prediction error at each level is bounded by
$M+M_q$. Thus the lower bound in Lemma~\ref{lem:curv} controls the
squared error even outside the neighborhood of radius $\delta_0$.
Averaging over covariates and design locations gives the following
consequence of the oracle inequality.

\begin{corollary}\label{thm:pred}
Under (A2)--(A5), for any finite grid, with $C=2\{1+(M+M_q)/\delta_0\}/c_0$,
\begin{equation}
 \frac{1}{K}\sum_{k=1}^K
 \|\widehat q_{\tau_k,n}-q_{\tau_k}^*\|_{n,\tau_k}^2
 \le C\{\mathcal{A}_n+2S_n+E_n\}.
 \label{eq:squared-oracle}
\end{equation}
If all conditions of Corollary~\ref{thm:consist} hold and
$\mathcal{A}_n\to0$, then for fixed $K$ and each $k=1,\ldots,K$,
\[
 \|\widehat q_{\tau_k,n}-q_{\tau_k}^*\|_{n,\tau_k}^2
 \xrightarrow{p}0.
\]
\end{corollary}

This conclusion averages over the sampling design. It does not by
itself imply pointwise consistency at a particular prediction site.

\subsection{Rate of convergence}
\label{sec:rate}

Consistency relative to the true quantiles above requires the joint approximation error
$\mathcal{A}_n$ in Theorem~\ref{thm:oracle} to vanish. We first show
when this condition holds for the non-crossing network and then
quantify the contribution of spatial dependence to the estimation error.

\begin{proposition}\label{prop:approx}
Suppose (A2)--(A5) hold for fixed training levels. Assume that
$q_{\tau_k}^*(\boldsymbol{x},\boldsymbol{s})=Q_k^*(\boldsymbol{x},T_n(\boldsymbol{s}))$ at the design sites, where the
$Q_k^*$ are fixed continuous functions on $\mathcal X\times\Omega$
bounded by $M_q<M$ and strictly ordered there. Suppose $\Theta_n$
eventually contains the zero-padded parameters of each fixed finite
ReLU network on $(\boldsymbol{x},\boldsymbol{t})$ with two shared hidden layers, an affine
baseline and a log-slope branch with one hidden layer taking the
shared output and $u$, provided its reconstructed training quantiles
satisfy (A4) with a strict margin for all sufficiently large $n$. With exact integration or quadrature mesh
tending to zero, $\mathcal{A}_n\to0$. Moreover,
\[
 0\le\mathcal{A}_{n,\tau_k}:=\inf_{\boldsymbol{\theta}\in\Theta_n}
 R_{\tau_k}(f_{\boldsymbol{\theta},k})-R_{\tau_k}(q_{\tau_k}^*)
 \le K\mathcal{A}_n .
\]
\end{proposition}

A compatible choice is a fixed-depth, widening ReLU network with
a growing parameter radius, restricted to the output bound in (A4).
For example, take $B_n$ and all hidden widths of order $n^\gamma$,
$0<\gamma<1/2$, and take the closed parameter ball of radius $n^\gamma$
intersected with the output constraint in (A4). This intersection
is compact by continuity and eventually nonempty by the construction
in the proof.
Then $W_n=O(n^{2\gamma})$ and $\mathcal C_n=O(n^{2\gamma}\log n)$,
which meets Lemma~\ref{lem:ulln}. The proof verifies approximation
for this choice. This sufficient condition concerns stable targets
on normalized coordinates; continuity on a different domain for each
$n$ alone would not suffice. In particular, fixed-scale fluctuations
in physical space need not admit a common normalized target.

For general target sequences the approximation error remains explicit.
For fixed $K$, (A1)--(A5) and the growth condition of
Lemma~\ref{lem:ulln}, each error below is bounded by
$C_K(\mathcal{A}_n+E_n)+O_p(r_n)$ for a constant $C_K$.
Condition (A6) absorbs the optimization term into the statistical rate.

\begin{corollary}\label{thm:rate}
Under (A1)--(A6) and the growth condition of
Lemma~\ref{lem:ulln}, suppose $K$ is fixed. The joint excess
risk, the level-specific excess risks and the squared prediction
errors satisfy
\begin{equation}
\label{eq:risk-rate}
\begin{aligned}
 J_n(\widehat{\boldsymbol{\theta}}_n)-J_n(\boldsymbol{q}^*)
   &= O_p(\mathcal{A}_n+r_n),\\
 \max_{1\le k\le K}\bigl\{R_{\tau_k}(\widehat q_{\tau_k,n})
                  -R_{\tau_k}(q_{\tau_k}^*)\bigr\}
   &= O_p(\mathcal{A}_n+r_n),\\
 \max_{1\le k\le K}
       \|\widehat q_{\tau_k,n}-q_{\tau_k}^*\|_{n,\tau_k}^2
   &= O_p(\mathcal{A}_n+r_n).
\end{aligned}
\end{equation}
\end{corollary}

\begin{remark}\label{rem:neff}
The quantity $n_{\mathrm{eff}}$ is a mixing-based variance bound
expressed in sample-size units, not an exact measure of information.
For fixed $\boldsymbol{\theta}$, the covariance inequality of
\citet[Cor.~1.1]{Rio2000} and the bound $|\widehat j_i(\boldsymbol{\theta})|\le\bar b$
give
\[
 \operatorname{Var}\{\widehat J_n(\boldsymbol{\theta})\}
 \le \frac{\bar b^2}{n^2}\sum_{i,j=1}^n \omega_{ij}
 =\frac{\bar b^2}{n_{\mathrm{eff}}}.
\]
For independent observations the off-diagonal weights vanish, so
$n_{\mathrm{eff}}=n$. Under (A1), $n_{\mathrm{eff}}\asymp n$ as shown before
Lemma~\ref{lem:spatial-bern}. Thus dependence affects the variance
bound but not the order of the estimation term in
\eqref{eq:risk-rate}. This is an upper bound for squared error,
not a claim of rate optimality.
\end{remark}

\subsection{Uniform consistency and prediction interval coverage}

Corollary~\ref{thm:rate} concerns a fixed set of $K$ training levels.
Monotonicity alone does not determine the quantiles between them.
To study the entire curve on $I=[\tau_L,\tau_U]$, consider grids
$\tau_L=\tau_1<\cdots<\tau_{K_n}=\tau_U$ with maximum spacing
$\Delta_n=\max_{j<K_n}(\tau_{j+1}-\tau_j)$.

For growing grids assume (A1)--(A6) uniformly and the complexity
condition of Lemma~\ref{lem:ulln} for the current network class.
The lemma then gives $S_n=O_p(r_n)$ directly.
Both $\mathcal{A}_n$ and $\mathcal C_n$ refer to the current grid.
Proposition~\ref{prop:approx} does not by itself control the rate
of $\mathcal{A}_n$ as $K_n$ increases.

\begin{theorem}\label{thm:process}
Under these growing-grid conditions, suppose the target quantile
function is Lipschitz in $\tau$ on $I$ with constant $L^*$ uniform
over locations and covariates. Then
\[
 \sup_{\tau\in I}\|\widehat q_{\tau,n}-q_\tau^*\|_{n,\tau}^2
 =O_p\bigl(K_n(\mathcal{A}_n+r_n)+\Delta_n^2\bigr).
\]
In particular, uniform consistency in the design-averaged squared norm
holds if $K_n(\mathcal{A}_n+r_n)\to0$ and $\Delta_n\to0$.
\end{theorem}

Uniformity here is over quantile levels, not spatial locations.
The factor $K_n$ arises when bounding the largest training-level
error by the sum of the errors. Between training levels, monotonicity
bounds the fitted quantile by its two neighbors, while the target
varies by at most $L^*\Delta_n$.

For example, suppose $r_n$ is determined independently of grid size
and $\mathcal A_n=O(r_n)$ along equally spaced grids with
$K_n\asymp r_n^{-1/3}$. Then $\Delta_n=O(K_n^{-1})$ and the bound
is $O_p(r_n^{2/3})$. The approximation condition here is additional
to the fixed-grid result of Proposition~\ref{prop:approx}.

For a prediction interval with trained endpoints, only the two endpoint
errors matter. Let $F_i(\cdot\mid\boldsymbol{x})$ denote the conditional
law of $Y_i$ given $\boldsymbol{X}_i=\boldsymbol{x}$, and let
$p_i(\boldsymbol{x})$ be the probability it assigns to the interval
$[\widehat q_{\tau_L,n}(\boldsymbol{x},\boldsymbol{s}_i),
\widehat q_{\tau_U,n}(\boldsymbol{x},\boldsymbol{s}_i)]$.

\begin{corollary}\label{thm:coverage}
For fixed $K_n=K$ under Corollary~\ref{thm:rate}, or for growing
$K_n$ under the grid conditions above, the design-averaged absolute
coverage error under the site-specific marginal response laws satisfies
\[
 \frac1n\sum_{i=1}^n\E_{\boldsymbol{X}'_i}
 \bigl|p_i(\boldsymbol{X}'_i)-(\tau_U-\tau_L)\bigr|
 =O_p\bigl(\sqrt{K_n(\mathcal{A}_n+r_n)}\bigr).
\]
Thus $K_n(\mathcal{A}_n+r_n)\to0$ suffices for nominal marginal
coverage, without requiring a refining grid or Lipschitz continuity
in the quantile level.
\end{corollary}

This result evaluates the fitted endpoints under the marginal response
law at each site with the fitted functions held fixed. It does not
guarantee empirical coverage or coverage conditional on the observed
training data.

\subsection{Approximation and representation efficiency of spatial embeddings}
\label{sec:embedding-theory}

The rate in \eqref{eq:risk-rate} leaves the approximation error
$\mathcal{A}_n$ unspecified. We first examine how the number of spatial
basis functions affects this error and the cost of estimation. We then
compare the representation of spatial features with and without the
embedding.

\begin{enumerate}
\item[(A7)] In normalized coordinates $\boldsymbol{t}=T_n(\boldsymbol{s})$, suppose the target
admits the integral representation \eqref{eq:nq-head} with
\[
 q_{\tau_L}^*(\boldsymbol{x},\boldsymbol{s})=f_0(\boldsymbol{x})+g_0(\boldsymbol{t}),\qquad
 \eta_u^*(\boldsymbol{x},\boldsymbol{s})=f_u(\boldsymbol{x})+g_u(\boldsymbol{t}),\quad u\in I,
\]
where $\eta^*$ is uniformly bounded. For $v\in\{0\}\cup I$ let
$\boldsymbol{w}_v$ be coefficient vectors for the actual Gaussian dictionary and set
\[
 a_n=\sup_v\|g_v-\boldsymbol{w}_v^{\mathsf T}\boldsymbol{\varphi}_n\|_{\infty,\Omega}.
\]
A single admissible network approximates the two branch targets
$f_v(\boldsymbol{x})+\boldsymbol{w}_v^{\mathsf T}\boldsymbol{\varphi}_n(\boldsymbol{t})$ jointly to uniform error
$\varepsilon_{f,n}$, with $v=0$ indexing the baseline. Its uniform
integration error is bounded by $\mathcal E_{U,n}$ (zero for exact
integration). All costs of realizing these weights and their level
dependence enter the same $W_n,R_n,L_{q,n}$ as in Lemma~\ref{lem:ulln}.
\end{enumerate}

We impose no quasi-uniformity or uniform coefficient bound on the
pooled centers. The following result separates the general error
transfer from a conditional polynomial approximation rate.

\begin{theorem}\label{thm:tradeoff}
Under the assumptions of Corollary~\ref{thm:rate} and (A7), for fixed $K$,
\[
 \max_{1\le k\le K}
 \|\widehat q_{\tau_k,n}-q_{\tau_k}^*\|_{n,\tau_k}^2
 =O_p\bigl(\varepsilon_{f,n}^2+a_n^2+\mathcal E_{U,n}^2+r_n\bigr).
\]
If, in addition, $a_n\le CG B_n^{-\beta_{\mathrm{app}}/d}$ for fixed $\beta_{\mathrm{app}},G>0$,
the spatial term can be replaced by $G^2B_n^{-2\beta_{\mathrm{app}}/d}$.
\end{theorem}

The polynomial bound is a property of the target and dictionary,
not a consequence of $K$-means or smoothness alone. The supplement constructs a fixed-width network for Gaussian
mixture baselines and level-independent Gaussian mixture log slopes,
verifying (A1)--(A7) with $\beta_{\mathrm{app}}=1$. For growing grids the same approximation
bound, if uniform, enters Theorem~\ref{thm:process} with its
$K_n$ factor and additional mesh error.

\begin{remark}\label{rem:balance}
Suppose the polynomial approximation bound holds and
$\mathcal C_n\asymp B_n(\log n)^a$ for a fixed $a\ge0$.
Since $n_{\mathrm{eff}}\asymp n$, balancing $B_n^{-2\beta_{\mathrm{app}}/d}$
against $r_n$ gives
\[
 B_n\asymp\{n/(\log n)^{a+1}\}^{d/(4\beta_{\mathrm{app}}+d)},\qquad
 r_n\asymp\{(\log n)^{a+1}/n\}^{2\beta_{\mathrm{app}}/(4\beta_{\mathrm{app}}+d)}.
\]
For every fixed $\beta_{\mathrm{app}}>0$, the exponent $d/(4\beta_{\mathrm{app}}+d)$ is below
one, so this choice satisfies Lemma~\ref{lem:ulln}. It gives an
$O_p(r_n)$ squared-error bound provided the branch and quadrature
errors squared are also $O(r_n)$. The supplement verifies these
conditions for a fixed-width example with $a=1$ and $\beta_{\mathrm{app}}=1$.
This balance of upper bounds does not establish optimality.
\end{remark}

The tradeoff does not by itself establish an advantage over raw
coordinates. To isolate the effect of the representation, we compare
a fixed Gaussian dictionary with a one-hidden-layer ReLU network on
the same spatial domain.

\begin{theorem}\label{thm:efficiency}
Write $\boldsymbol{w}=(w_1,\ldots,w_B)^{\mathsf T}$ and let $C_B=\{\boldsymbol{c}_1,\ldots,\boldsymbol{c}_B\}\subset\Omega$ be fixed centers at least
$\delta>0$ from the boundary. For $0<\ell<1$ with
$\ell\le 2\delta/\sqrt d$, set
$\kappa_{\ell,\boldsymbol{c}}(\boldsymbol{s})=\exp\{-\|\boldsymbol{s}-\boldsymbol{c}\|^2/(2\ell^2)\}$.
\begin{enumerate}
\item[(i)] Every function in
$\mathcal G(\ell,C_B)=
\{\sum_{j=1}^B w_j\kappa_{\ell,\boldsymbol{c}_j}:\|\boldsymbol{w}\|_1\le1\}$
is represented exactly by a linear combination of the fixed features
with $B$ trainable weights.
\item[(ii)] For any $\boldsymbol{c}\in C_B$ and any one-hidden-layer ReLU network
$\widehat g$ with $W\ge1$ parameters acting on raw coordinates,
\[
 \|\widehat g-\kappa_{\ell,\boldsymbol{c}}\|_{L^2(\Omega)}
 \ge c_*\,\ell^{d/2}(W+1)^{-2},
\]
where $c_*>0$ is independent of $W$ and $\ell$. Thus accuracy
$\varepsilon$ requires $W+1\ge\sqrt{c_*}\,\ell^{d/4}\varepsilon^{-1/2}$.
\end{enumerate}
\end{theorem}

At the same spatial parameter budget ($W=B$), the embedded model
represents each dictionary element exactly, whereas the shallow
coordinate network incurs a positive approximation error. This
comparison concerns the fixed feature class, not arbitrary deep
networks or the relative merits of different center placements.

\section{Simulation studies}
\label{sec:simulation}

\subsection{Simulation design}
\label{sec:sim-design}

The simulations assess the finite-sample predictive performance of
NCQDK under four combinations of spatial structure and noise
distribution. Additional comparisons examine the roles of joint
quantile estimation and spatial representation.

In the simulations and application, we suppress the sample-size
subscript in $\widehat q_{\tau,n}$. At each location $\boldsymbol{s}$,
we generate a response with covariate signal $f$, spatial signal
$\xi$ and noise $\varepsilon$:
\begin{equation}
 Y(\boldsymbol{s})=f(\boldsymbol{X})+\xi(\boldsymbol{s})+\varepsilon(\boldsymbol{s}),
 \label{eq:sim-model}
\end{equation}
where $\boldsymbol{X}=(X_1,\ldots,X_5)^{\mathsf T}$ has independent standard
normal components and the errors
$\varepsilon(\boldsymbol{s})$ are independent across sites. We standardize the
covariate signal
\[
 f(\boldsymbol{X})=0.5X_1^2+1.5\sin(\pi X_2)+2|X_3-0.5|
      +0.5X_4^2+1.5\sin(\pi X_5)
\]
and the spatial signal separately to unit variance.

\emph{Scenario 1 (1D-GP).} We sample locations independently and
uniformly on $[0,1]$ and generate a stationary, mean-zero Gaussian
process with covariance $\exp(-|\boldsymbol{s}-\boldsymbol{s}'|/0.1)$ by Cholesky factorization.
The errors follow $N(0,\sigma^2)$.

\emph{Scenario 2 (2D-NS).} We sample locations independently and
uniformly on $[0,1]^2$. For $\boldsymbol{s}=(s_x,s_y)^{\mathsf T}$ and $\bar s=(s_x+s_y)/2$,
the nonstationary signal before standardization is
\[
 \xi(\boldsymbol{s})=\sin\{30(\bar s-0.9)^4\}\cos\{2(\bar s-0.9)\}
        +(\bar s-0.9)/2.
\]
The errors again follow $N(0,\sigma^2)$.

\emph{Scenarios 3 and 4 (2D-HT and 2D-HE).} We retain the design
and spatial signal of Scenario~2 but vary the error distribution.
In 2D-HT, $\varepsilon(\boldsymbol{s})=\sigma T_3/\sqrt{3}$, where $T_3$ has a
Student's $t$ distribution with three degrees of freedom. In 2D-HE,
$\varepsilon(\boldsymbol{s})\sim N(0,\sigma^2(0.3+1.4\bar s))$. Both designs
preserve the average error variance $\sigma^2$.

We use $n\in\{1000,2000\}$ in one dimension and $n\in\{900,1600\}$
in two dimensions. We vary $\sigma^2\in\{0.01,0.1,1\}$ in Scenarios~1
and~2 and set $\sigma^2=0.1$ in Scenarios~3 and~4. Each configuration
has 100 replications. Within each replication, all methods share the
same data and random 70\% training and 30\% test split.
These fixed-domain experiments assess prediction under random
sampling rather than the increasing-domain regime of
Section~\ref{sec:theory}. The Gaussian covariates also have unbounded
support, unlike those in the theoretical analysis.

\subsection{Competing methods and implementation}
\label{sec:sim-methods}

The comparison includes two kriging predictors and two neural
quantile regression models as baselines for NCQDK.
For quantile kriging (QK) \citep{PlumleeTuo2014}, we use $\boldsymbol{X}$ alone
with a scaled radial basis function kernel and additive white noise.
For QK-s, we fit a linear trend in $\boldsymbol{X}$ by ordinary least squares and
use a radial basis function kernel on $\boldsymbol{s}$ for the residuals.
For both variants, we maximize the Gaussian process marginal likelihood
on the same subsample of at most 200 training observations, with three
optimizer restarts.

The quantile regression neural networks QR-NN and QR-NN-s take $\boldsymbol{X}$
and $(\boldsymbol{X},\boldsymbol{s})$ as inputs, respectively. For NCQDK, we augment $(\boldsymbol{X},\boldsymbol{s})$ with
$B=696$ Gaussian basis functions of bandwidth $\ell=0.25$. We select
the centers by $K$-means clustering at six resolutions, with 16, 32,
64, 128, 200, and 256 centers, respectively.

All three neural network methods use two hidden ReLU layers with
64 and 32 units, respectively, and Adam with a learning rate of
$5\times10^{-4}$ and a batch size of 64. We train QR-NN and QR-NN-s
for 50 epochs per quantile level and NCQDK for 150 epochs across
all three levels jointly.

At each $\tau\in\{0.1,0.5,0.9\}$, we evaluate
the mean test check loss
\[
 \frac{1}{|\mathcal T|}\sum_{i\in\mathcal T}
 \rho_\tau\{Y(\boldsymbol{s}_i)-\widehat q_\tau(\boldsymbol{X}_i,\boldsymbol{s}_i)\},
\]
where $\mathcal T$ indexes the test sites. Lower values indicate
better out-of-sample quantile predictions.

\subsection{Predictive performance}
\label{sec:sim-performance}

Tab.~\ref{tab:p2_gp1d}--\ref{tab:p2_new} report results for the
16 simulation configurations at three quantile levels. NCQDK has
the lowest mean test loss in all 48 comparisons. Its overall mean
is 0.2509, a 16.5\% reduction relative to QK-s (0.3005), the strongest
baseline on average. The corresponding means are 0.3125 for QR-NN-s,
0.3398 for QR-NN and 0.3557 for QK. The paired difference between
NCQDK and QK-s exceeds two paired standard errors in 47 of 48
comparisons, without adjustment for multiple testing.

\begin{table}[htbp]
  \centering
  \footnotesize
  \setlength{\tabcolsep}{3.5pt}
  \caption{Mean test check loss (standard deviation) over 100 replications for 1D-GP. Bold indicates the lowest mean in each row.}
  \label{tab:p2_gp1d}
  \begin{tabular}{lcccccc@{\hspace{0.8em}}c}
    \toprule
    $\sigma^2$ & $n$ & $\tau$ & QK & QK-s & QR-NN & QR-NN-s & \textbf{NCQDK} \\
    \midrule
    0.01 & 1000 & 0.1 & 0.230 (0.02) & 0.179 (0.01) & 0.226 (0.02) & 0.212 (0.02) & \textbf{0.158 (0.01)} \\
     &  & 0.5 & 0.528 (0.02) & 0.431 (0.02) & 0.500 (0.02) & 0.466 (0.04) & \textbf{0.352 (0.02)} \\
     &  & 0.9 & 0.232 (0.02) & 0.203 (0.02) & 0.223 (0.02) & 0.208 (0.02) & \textbf{0.157 (0.02)} \\
     & 2000 & 0.1 & 0.229 (0.02) & 0.179 (0.01) & 0.215 (0.02) & 0.198 (0.02) & \textbf{0.147 (0.01)} \\
     &  & 0.5 & 0.524 (0.02) & 0.428 (0.02) & 0.480 (0.02) & 0.432 (0.05) & \textbf{0.338 (0.02)} \\
     &  & 0.9 & 0.230 (0.02) & 0.201 (0.01) & 0.216 (0.02) & 0.199 (0.02) & \textbf{0.148 (0.01)} \\
    0.1 & 1000 & 0.1 & 0.233 (0.02) & 0.188 (0.02) & 0.230 (0.02) & 0.219 (0.02) & \textbf{0.169 (0.02)} \\
     &  & 0.5 & 0.532 (0.02) & 0.447 (0.03) & 0.511 (0.02) & 0.490 (0.03) & \textbf{0.382 (0.03)} \\
     &  & 0.9 & 0.234 (0.02) & 0.209 (0.02) & 0.226 (0.02) & 0.216 (0.02) & \textbf{0.172 (0.02)} \\
     & 2000 & 0.1 & 0.236 (0.01) & 0.191 (0.01) & 0.225 (0.01) & 0.208 (0.02) & \textbf{0.158 (0.01)} \\
     &  & 0.5 & 0.539 (0.02) & 0.453 (0.02) & 0.497 (0.02) & 0.455 (0.05) & \textbf{0.364 (0.02)} \\
     &  & 0.9 & 0.235 (0.01) & 0.213 (0.01) & 0.221 (0.01) & 0.207 (0.02) & \textbf{0.161 (0.01)} \\
    1.0 & 1000 & 0.1 & 0.292 (0.02) & 0.256 (0.01) & 0.289 (0.02) & 0.280 (0.02) & \textbf{0.251 (0.02)} \\
     &  & 0.5 & 0.669 (0.03) & 0.598 (0.03) & 0.649 (0.03) & 0.628 (0.03) & \textbf{0.556 (0.03)} \\
     &  & 0.9 & 0.298 (0.02) & 0.272 (0.02) & 0.287 (0.02) & 0.279 (0.02) & \textbf{0.252 (0.02)} \\
     & 2000 & 0.1 & 0.294 (0.01) & 0.259 (0.01) & 0.284 (0.01) & 0.275 (0.02) & \textbf{0.237 (0.01)} \\
     &  & 0.5 & 0.670 (0.02) & 0.601 (0.02) & 0.634 (0.02) & 0.610 (0.03) & \textbf{0.537 (0.02)} \\
     &  & 0.9 & 0.298 (0.02) & 0.273 (0.01) & 0.286 (0.01) & 0.276 (0.02) & \textbf{0.241 (0.01)} \\
    \bottomrule
  \end{tabular}
\end{table}

\begin{table}[htbp]
  \centering
  \footnotesize
  \setlength{\tabcolsep}{3.5pt}
  \caption{Mean test check loss (standard deviation) over 100 replications for 2D-NS. Bold indicates the lowest mean in each row.}
  \label{tab:p2_ns2d}
  \begin{tabular}{lcccccc@{\hspace{0.8em}}c}
    \toprule
    $\sigma^2$ & $n$ & $\tau$ & QK & QK-s & QR-NN & QR-NN-s & \textbf{NCQDK} \\
    \midrule
    0.01 & 900 & 0.1 & 0.245 (0.01) & 0.176 (0.01) & 0.246 (0.02) & 0.206 (0.01) & \textbf{0.152 (0.01)} \\
     &  & 0.5 & 0.527 (0.03) & 0.422 (0.02) & 0.499 (0.03) & 0.456 (0.03) & \textbf{0.329 (0.02)} \\
     &  & 0.9 & 0.214 (0.02) & 0.199 (0.02) & 0.203 (0.01) & 0.202 (0.01) & \textbf{0.155 (0.01)} \\
     & 1600 & 0.1 & 0.243 (0.01) & 0.177 (0.01) & 0.239 (0.01) & 0.192 (0.01) & \textbf{0.140 (0.01)} \\
     &  & 0.5 & 0.526 (0.02) & 0.421 (0.01) & 0.482 (0.02) & 0.388 (0.02) & \textbf{0.314 (0.01)} \\
     &  & 0.9 & 0.214 (0.01) & 0.199 (0.01) & 0.196 (0.01) & 0.194 (0.01) & \textbf{0.140 (0.01)} \\
    0.1 & 900 & 0.1 & 0.251 (0.01) & 0.187 (0.01) & 0.252 (0.01) & 0.215 (0.01) & \textbf{0.166 (0.01)} \\
     &  & 0.5 & 0.542 (0.03) & 0.444 (0.02) & 0.517 (0.03) & 0.476 (0.03) & \textbf{0.357 (0.02)} \\
     &  & 0.9 & 0.225 (0.01) & 0.209 (0.01) & 0.214 (0.01) & 0.214 (0.01) & \textbf{0.169 (0.01)} \\
     & 1600 & 0.1 & 0.250 (0.01) & 0.185 (0.01) & 0.246 (0.01) & 0.203 (0.01) & \textbf{0.149 (0.01)} \\
     &  & 0.5 & 0.541 (0.02) & 0.441 (0.02) & 0.499 (0.02) & 0.410 (0.02) & \textbf{0.337 (0.01)} \\
     &  & 0.9 & 0.220 (0.01) & 0.207 (0.01) & 0.205 (0.01) & 0.204 (0.01) & \textbf{0.153 (0.01)} \\
    1.0 & 900 & 0.1 & 0.301 (0.02) & 0.259 (0.02) & 0.306 (0.02) & 0.286 (0.02) & \textbf{0.257 (0.02)} \\
     &  & 0.5 & 0.670 (0.04) & 0.593 (0.03) & 0.655 (0.03) & 0.628 (0.03) & \textbf{0.547 (0.03)} \\
     &  & 0.9 & 0.288 (0.02) & 0.268 (0.02) & 0.277 (0.02) & 0.278 (0.02) & \textbf{0.251 (0.02)} \\
     & 1600 & 0.1 & 0.301 (0.02) & 0.260 (0.01) & 0.296 (0.01) & 0.273 (0.01) & \textbf{0.242 (0.01)} \\
     &  & 0.5 & 0.673 (0.03) & 0.596 (0.02) & 0.638 (0.02) & 0.592 (0.03) & \textbf{0.532 (0.02)} \\
     &  & 0.9 & 0.289 (0.02) & 0.271 (0.01) & 0.274 (0.01) & 0.273 (0.01) & \textbf{0.242 (0.02)} \\
    \bottomrule
  \end{tabular}
\end{table}

\begin{table}[htbp]
  \centering
  \footnotesize
  \setlength{\tabcolsep}{3.5pt}
  \caption{Mean test check loss (standard deviation) over 100 replications for 2D-HT and 2D-HE. Bold indicates the lowest mean in each row.}
  \label{tab:p2_new}
  \begin{tabular}{lcccccc@{\hspace{0.8em}}c}
    \toprule
    Scenario & $n$ & $\tau$ & QK & QK-s & QR-NN & QR-NN-s & \textbf{NCQDK} \\
    \midrule
    2D-HT & 900 & 0.1 & 0.249 (0.02) & 0.186 (0.01) & 0.253 (0.02) & 0.215 (0.01) & \textbf{0.162 (0.02)} \\
     &  & 0.5 & 0.537 (0.02) & 0.437 (0.02) & 0.513 (0.02) & 0.477 (0.03) & \textbf{0.349 (0.02)} \\
     &  & 0.9 & 0.223 (0.02) & 0.206 (0.02) & 0.211 (0.01) & 0.212 (0.01) & \textbf{0.164 (0.01)} \\
     & 1600 & 0.1 & 0.251 (0.01) & 0.187 (0.01) & 0.250 (0.01) & 0.204 (0.01) & \textbf{0.149 (0.01)} \\
     &  & 0.5 & 0.539 (0.02) & 0.440 (0.02) & 0.500 (0.02) & 0.412 (0.03) & \textbf{0.333 (0.01)} \\
     &  & 0.9 & 0.222 (0.01) & 0.207 (0.01) & 0.205 (0.01) & 0.203 (0.01) & \textbf{0.151 (0.01)} \\
    2D-HE & 900 & 0.1 & 0.248 (0.01) & 0.185 (0.01) & 0.250 (0.02) & 0.216 (0.01) & \textbf{0.165 (0.01)} \\
     &  & 0.5 & 0.544 (0.03) & 0.439 (0.02) & 0.519 (0.02) & 0.479 (0.03) & \textbf{0.353 (0.02)} \\
     &  & 0.9 & 0.223 (0.02) & 0.203 (0.01) & 0.213 (0.01) & 0.212 (0.01) & \textbf{0.165 (0.02)} \\
     & 1600 & 0.1 & 0.247 (0.01) & 0.186 (0.01) & 0.242 (0.01) & 0.204 (0.01) & \textbf{0.151 (0.01)} \\
     &  & 0.5 & 0.544 (0.02) & 0.443 (0.02) & 0.503 (0.02) & 0.413 (0.02) & \textbf{0.337 (0.01)} \\
     &  & 0.9 & 0.222 (0.01) & 0.207 (0.01) & 0.205 (0.01) & 0.203 (0.01) & \textbf{0.151 (0.01)} \\
    \bottomrule
  \end{tabular}
\end{table}

In both Gaussian scenarios, the relative advantage of NCQDK over
QK-s narrows as the noise variance increases. Averaging the losses
over sample sizes and quantile levels, the reduction in 1D-GP falls
from approximately 20\% at $\sigma^2=0.01$ to 8\% at $\sigma^2=1$.
In 2D-NS, the corresponding reduction falls from 23\% to 8\%.
The effect of sample size is consistent across all four scenarios:
NCQDK has a lower mean loss at the larger sample size in all
24 comparisons for matched noise and quantile levels.

Tab.~\ref{tab:p2_new} shows that the improvement persists under
heavy-tailed and heteroscedastic errors. Across these two scenarios, the mean
loss of NCQDK is 35.0\% lower than that of the covariate-only QK.
These comparisons leave open how much of the gain remains when
the networks use the same inputs.

\subsection{Ablation studies}
\label{sec:sim-ablation}

QR-NN-s and the joint non-crossing network without radial basis
features (NCQDK-nR) use identical covariates and coordinates. Under the training schedules in
Section~\ref{sec:sim-methods}, NCQDK-nR reduces the overall mean loss
from 0.3125 to 0.2970, with lower losses in 47 of 48 comparisons.
As shown in Tab.~\ref{tab:sim-ablation}, adding the spatial embedding
reduces the mean further to 0.2509, with gains in all 48 comparisons.

\begin{table}[htbp]
 \centering
 \footnotesize
 \caption{Mean test check loss across the 48 scenario, sample size,
 noise and quantile combinations. All networks use covariates and coordinates.}
 \label{tab:sim-ablation}
 \begin{tabular}{lccc}
 \toprule
 Method & Joint non-crossing fit & RBF embedding & Mean loss \\
 \midrule
 QR-NN-s & No & No & 0.3125 \\
 NCQDK-nR & Yes & No & 0.2970 \\
 NCQDK & Yes & Yes & \textbf{0.2509} \\
 \bottomrule
 \end{tabular}
\end{table}

To examine the role of basis construction, we replace the $K$-means Gaussian basis with the regular-grid
Wendland basis of DeepKriging \citep{ChenEtAl2024}, holding the data,
network architecture, training budget, and random seeds fixed.
Tab.~\ref{tab:p2_basis} shows that the Gaussian construction reduces
the overall mean loss by 42.8\%, from 0.4385 to 0.2509. The reduction is about
57\% at the two tail levels, compared with 18\% at the median.
This comparison evaluates the kernel and center placement together,
not the effect of $K$-means alone.

\begin{table}[htbp]
  \centering
  \footnotesize
  \setlength{\tabcolsep}{4pt}
  \caption{Mean test check loss for $K$-means Gaussian and regular-grid Wendland bases, averaged over both sample sizes and all three quantile levels. Reductions are relative to the grid construction.}
  \label{tab:p2_basis}
  \begin{tabular}{lcccc}
    \toprule
    Scenario & $\sigma^2$ & $K$-means & Grid & Reduction \\
    \midrule
    1D-GP & 0.01 & 0.2166 & 0.3044 & 28.8\% \\
    1D-GP & 0.10 & 0.2342 & 0.3310 & 29.3\% \\
    1D-GP & 1.00 & 0.3457 & 0.5034 & 31.3\% \\
    2D-NS & 0.01 & 0.2050 & 0.4090 & 49.9\% \\
    2D-NS & 0.10 & 0.2217 & 0.4355 & 49.1\% \\
    2D-NS & 1.00 & 0.3453 & 0.6585 & 47.6\% \\
    2D-HT & 0.10 & 0.2181 & 0.4329 & 49.6\% \\
    2D-HE & 0.10 & 0.2204 & 0.4329 & 49.1\% \\
    \bottomrule
  \end{tabular}
\end{table}

Section~B of the Supplementary Material examines sensitivity to
spatial smoothness and correlation length using a Mat\'ern process.
NCQDK has the lowest mean check loss at the median in all nine
configurations.

\section{Application to bathymetric reconstruction}
\label{sec:application}

\subsection{Study area and data}

A central challenge in bathymetric reconstruction is to infer seafloor
relief between ship tracks. Shipborne soundings measure water depth
directly along survey lines, whereas satellite-derived gravity data
provide indirect information about seafloor relief over a much wider
area \citep{SmithSandwell1997,AnnanEtAl2024}. Because both survey
density and terrain vary across a region, we seek to estimate not
only the median seafloor elevation but also how predictive uncertainty
varies from one location to another.

We examine this problem in the western Philippine Sea east of Luzon,
where the study area spans $124^{\circ}$--$129^{\circ}$E and
$19^{\circ}$--$24^{\circ}$N. A deep trench in the north gives rise
to sharp changes in elevation along its flanks.
Fig.~\ref{fig:realpanels}a shows the uneven survey coverage, with
closely spaced ship tracks in some areas and wide gaps in others.
The shipborne and gravity grids are described by
\citet{SandwellEtAl2026}. The shipborne data come from the sounding
component of the SRTM15+ compilation \citep{TozerEtAl2019}.
Only measured elevations enter the analysis; cells without soundings
remain missing.
To construct the response on a $1'\times1'$ grid, we divide the
$15''$ sounding grid into nonoverlapping $4\times4$ blocks and
average the available measurements in each block. Of the 90,000
cells in the resulting $300\times300$ grid, 66,598 (74.0\%) contain
at least one sounding. The remaining 23,402 cells have no observed
elevation and are the primary targets of reconstruction.

For each surveyed cell at location $\boldsymbol{s}$, we define
$Y(\boldsymbol{s})$ as the mean seafloor elevation relative to sea
level. Observed cell means range from approximately $-7900$ to
$-700$~m, with a median of $-5573$~m. Because elevation is negative
below sea level, the 0.95 conditional quantile represents relatively
shallow water and the 0.05 conditional quantile relatively deep water.

In contrast to the soundings, the four gravity covariates cover
all 90,000 cells. Derived from Surface Water and Ocean Topography
(SWOT) altimetry \citep{YuEtAl2024SWOT}, they comprise the free-air
gravity anomaly, the vertical gravity gradient, and the east and
north components of the deflection of the vertical. Gaps in the gravity anomaly grid were
filled with version~32 of the Scripps Institution of Oceanography
marine gravity model \citep{SandwellEtAl2026}.
We combine these covariates with the spatial coordinates in NCQDK
to reconstruct the conditional median elevation and map how the
spread between the lower and upper quantiles varies across the region.

\subsection{Experimental design}

Predictive performance is assessed by five-fold cross-validation
on a uniform random sample of 5,000 surveyed cells. All methods in
Section~\ref{sec:sim-methods} use the same folds, each with 4,000
training cells and 1,000 test cells. This design evaluates
interpolation at randomly withheld surveyed sites.

Each method predicts conditional quantiles at
$\tau\in\{0.05,\allowbreak 0.10,\allowbreak 0.50,\allowbreak 0.90,\allowbreak 0.95\}$. The neural networks retain
the architecture used in the simulations. We train NCQDK for
250 epochs using Adam with a learning rate of $3\times10^{-4}$ and a
batch size of 64, whereas the separate networks are trained for
50 epochs per quantile level. As in the simulations, the GP
subsample contains at most 200 training cells. Section~C of the
Supplementary Material reports sensitivity to training duration,
basis construction, GP subsample size, and computing times.

Mean test check loss measures predictive accuracy at each quantile level. For the
central $90\%$ prediction interval at test site $i$ with endpoints
$L_i=\widehat q_{0.05}(\boldsymbol{s}_i)$ and
$U_i=\widehat q_{0.95}(\boldsymbol{s}_i)$, we report empirical coverage
probability (ECP), mean width and the mean scaled interval score. For an observed elevation $y$, this score is
\[
 \mathrm{SIS}(y;L_i,U_i)=\rho_{0.05}(y-L_i)+\rho_{0.95}(y-U_i).
\]
This score equals $0.05$ times the standard interval score and
penalizes both width and missed observations. No post-hoc calibration is applied.

For the final maps, we refit NCQDK to all 66,598 surveyed cells
using the same hyperparameters and predict at all 90,000 grid cells.
These full-data predictions are separate from the held-out predictions
used for model comparison.

\subsection{Results}

NCQDK achieves the lowest mean test check loss at all five quantile
levels in Tab.~\ref{tab:realdata}. At the median, the loss decreases
from 80.83~m for QR-NN, the strongest baseline, to 50.03~m for NCQDK.
Since the median check loss equals half the absolute error, this
corresponds to a reduction in mean absolute elevation error from
about 162 to 100~m. The gains extend to both tails. Relative to QR-NN,
NCQDK reduces the loss by 28.7\% at $\tau=0.05$ and 33.7\% at
$\tau=0.95$, indicating improved prediction of both the deeper and
shallower ends of the conditional elevation distribution.

The baseline comparisons reveal that the benefit of including spatial
coordinates depends on how they enter the model. QK-s, which models spatial dependence in the residuals,
outperforms QK at every quantile level. By contrast, adding raw coordinates to QR-NN increases the loss
at all five levels. The difference is largest at $\tau=0.90$, where
the loss rises from 40.74 to 54.51~m. NCQDK achieves 25.03~m at this
level, although its comparison with QR-NN-s reflects differences in
both spatial representation and joint quantile estimation.

A closer comparison with separately fitted spatial networks appears
in Section~C of the Supplementary Material. The 250-epoch joint fit
has lower mean losses at four of the five levels, whereas the separate
fits perform slightly better at $\tau=0.95$ (16.66 versus 16.83~m).
At 50 epochs, the joint fit improves on the separate fits only at
the median, indicating that the comparison depends on training duration.

\begin{table}[htbp]
  \centering
  \caption{Mean test check loss (m) across five folds, with between-fold
  standard deviations in parentheses. Bold indicates the lowest mean
  at each quantile level.}
  \label{tab:realdata}
  \resizebox{\textwidth}{!}{%
  \begin{tabular}{lccccc}
    \hline
    Method & $\tau=0.05$ & $\tau=0.1$ & $\tau=0.5$ & $\tau=0.9$ & $\tau=0.95$ \\
    \hline
    QK & 25.90 (1.09) & 43.10 (1.50) & 98.41 (3.48) & 55.17 (3.79) & 36.21 (3.86) \\
    QK-s & 24.14 (0.51) & 39.19 (1.12) & 82.94 (3.06) & 44.25 (3.60) & 28.81 (3.44) \\
    QR-NN & 19.97 (1.14) & 33.61 (1.85) & 80.83 (2.73) & 40.74 (1.47) & 25.40 (0.88) \\
    QR-NN-s & 24.72 (2.45) & 41.92 (3.02) & 91.40 (7.16) & 54.51 (9.78) & 33.24 (1.32) \\
    NCQDK & \textbf{14.23 (0.83)} & \textbf{23.19 (0.85)} & \textbf{50.03 (1.44)} & \textbf{25.03 (1.27)} & \textbf{16.83 (1.43)} \\
    \hline
  \end{tabular}}
\end{table}

The smaller losses at the two outer quantiles translate into a
lower interval score, but not into better coverage.
Tab.~\ref{tab:realcov} shows that, relative to QR-NN, NCQDK reduces
the mean width of the nominal 90\% intervals by 47.1\%, from 670.3
to 354.4~m, and the mean SIS by 31.6\%, from 45.37 to 31.05~m.
Empirical coverage, however, falls from 88.8\% to 83.6\%, the lowest
among the five methods. QR-NN-s attains the nominal coverage but
produces the widest intervals at 880.4~m on average. Thus, the
advantage of NCQDK under the interval score comes with a coverage
shortfall of 6.4 percentage points.

\begin{table}[htbp]
  \centering
  \caption{Five-fold cross-validation results for nominal 90\% prediction
  intervals. ECP denotes empirical coverage probability and SIS the
  scaled interval score. Bold indicates the smallest width and SIS.}
  \label{tab:realcov}
  \begin{tabular}{lccc}
    \hline
    Method & ECP & Mean width (m) & SIS (m) \\
    \hline
    QK & 0.906 & 824.4 & 62.11 \\
    QK-s & 0.921 & 760.1 & 52.95 \\
    QR-NN & 0.888 & 670.3 & 45.37 \\
    QR-NN-s & 0.900 & 880.4 & 57.96 \\
    NCQDK & 0.836 & \textbf{354.4} & \textbf{31.05} \\
    \hline
  \end{tabular}
\end{table}

\begin{figure}[htbp]
  \centering
  \begin{subfigure}{0.49\textwidth}
    \includegraphics[width=\textwidth]{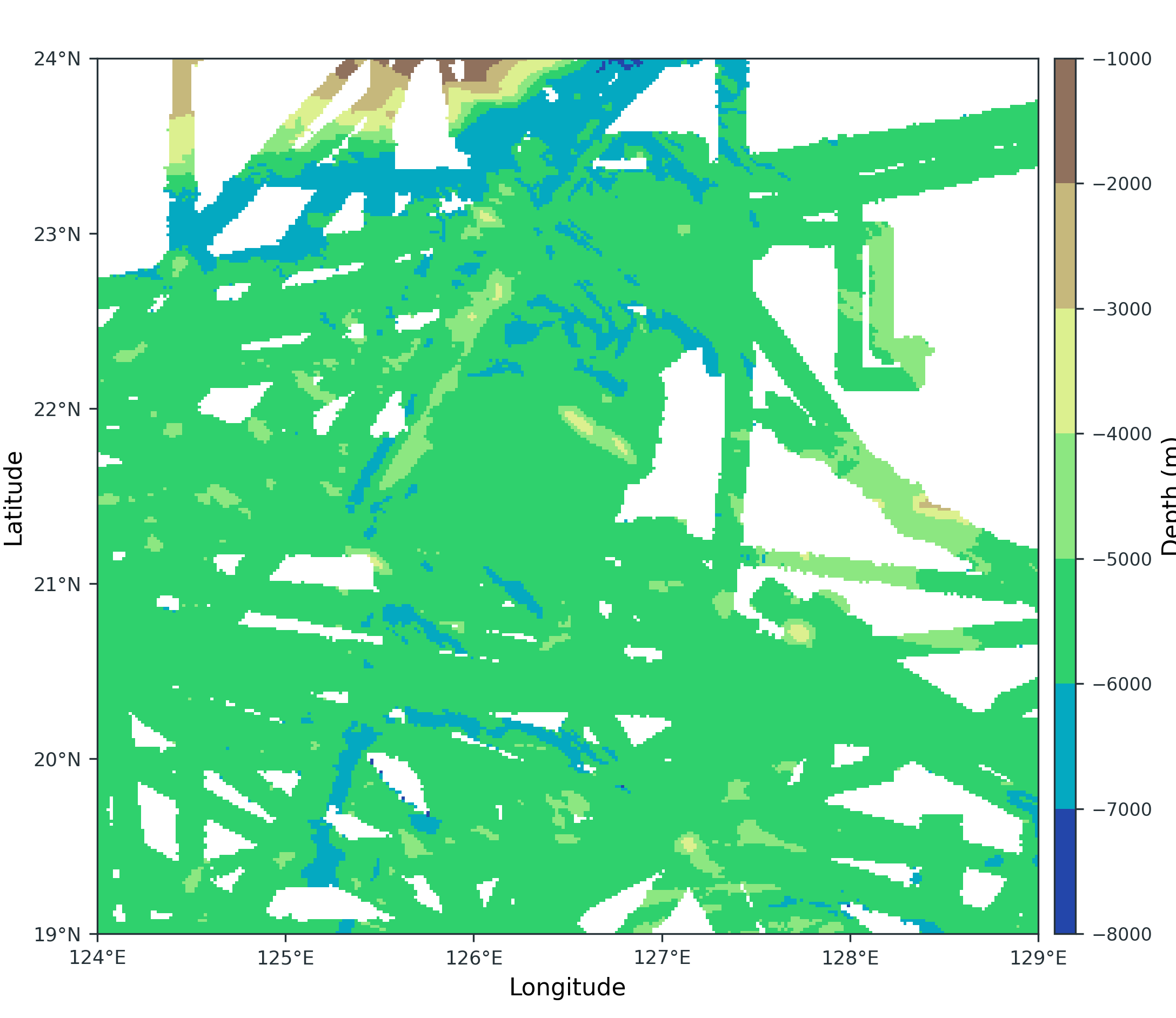}
    \caption{Observed seafloor elevation}
  \end{subfigure}\hfill
  \begin{subfigure}{0.49\textwidth}
    \includegraphics[width=\textwidth]{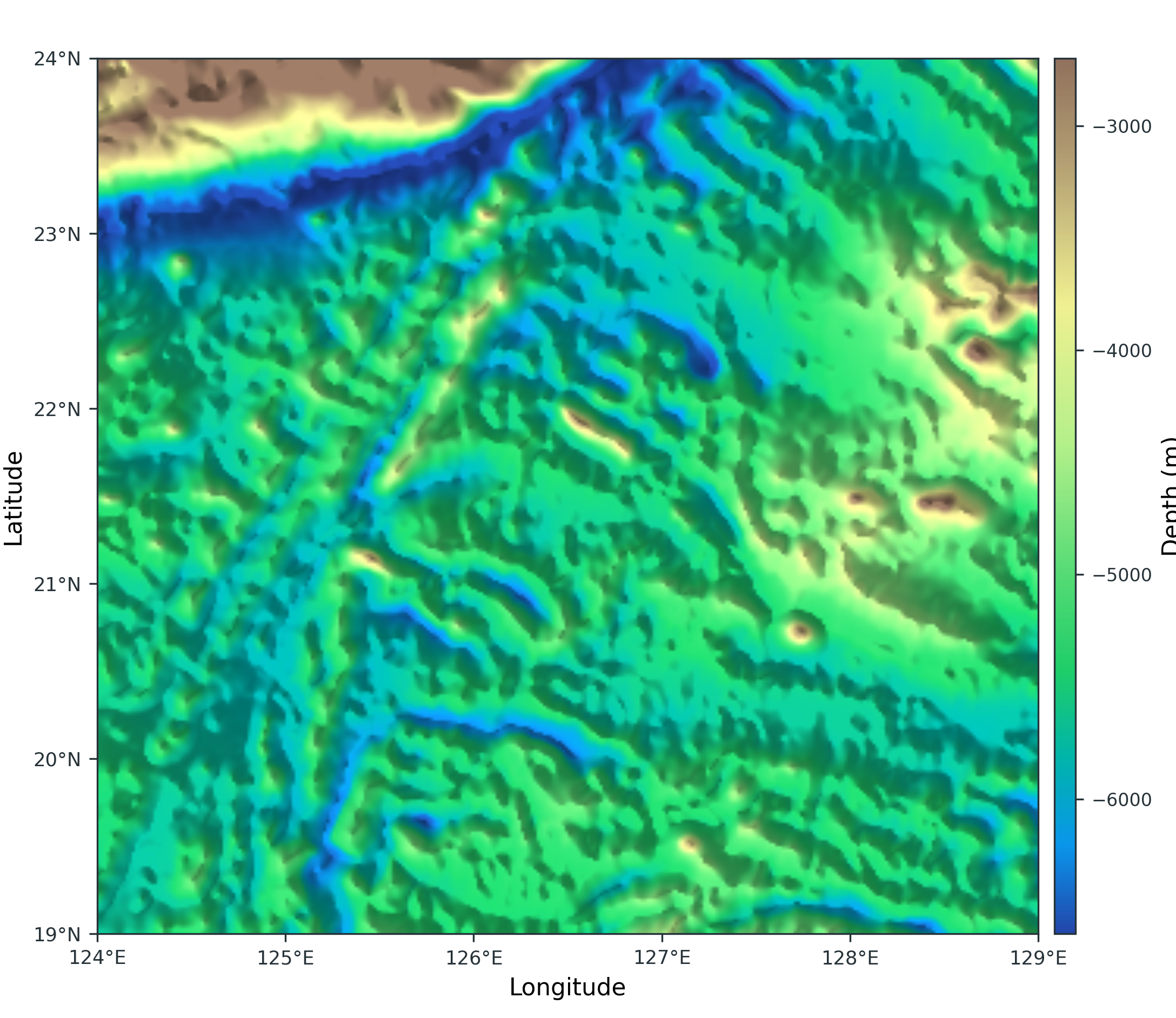}
    \caption{Predicted median elevation}
  \end{subfigure}
  \vskip 0.5em
  \begin{subfigure}{0.49\textwidth}
    \includegraphics[width=\textwidth]{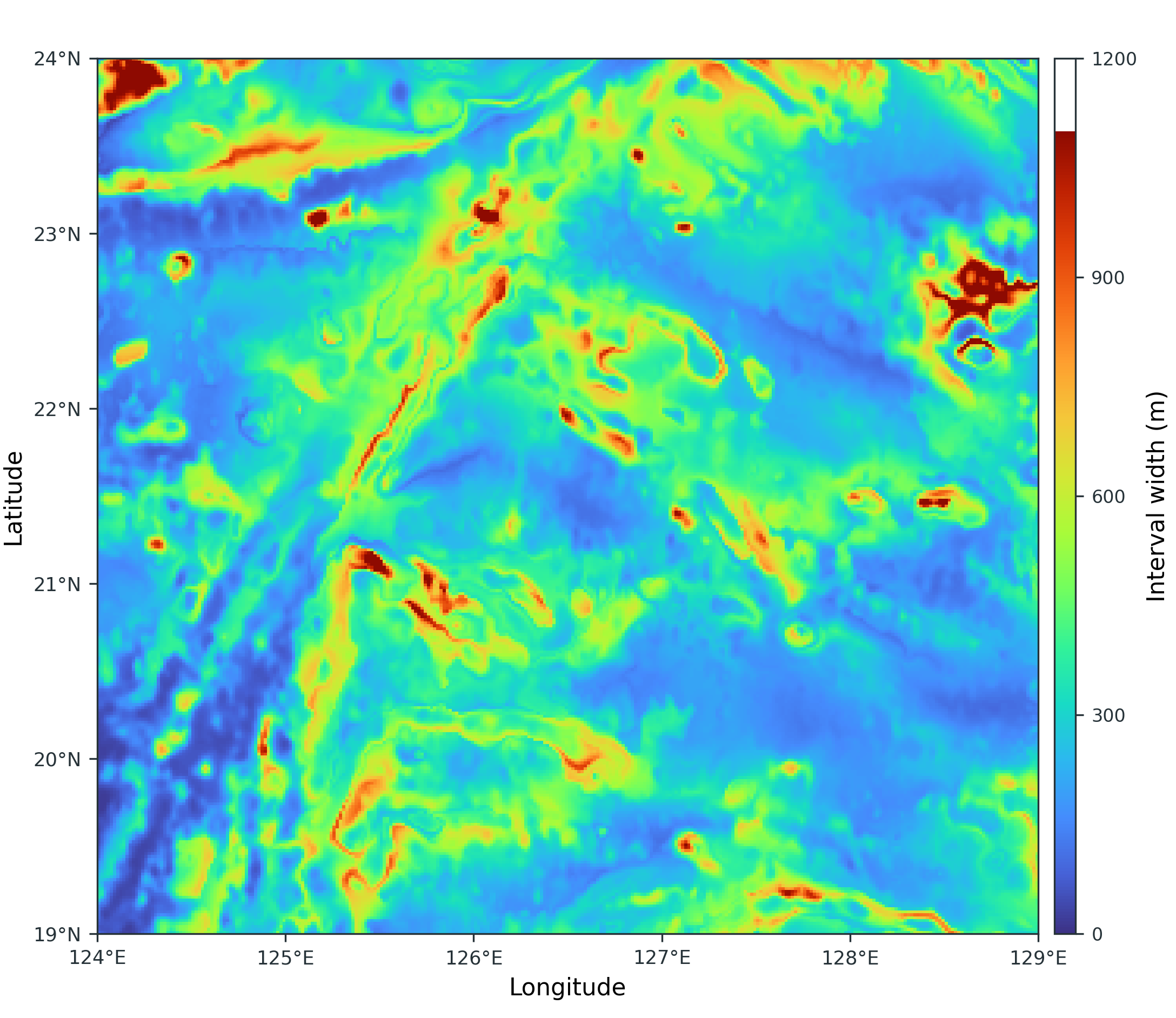}
    \caption{Prediction interval width}
  \end{subfigure}\hfill
  \begin{subfigure}{0.49\textwidth}
    \includegraphics[width=\textwidth]{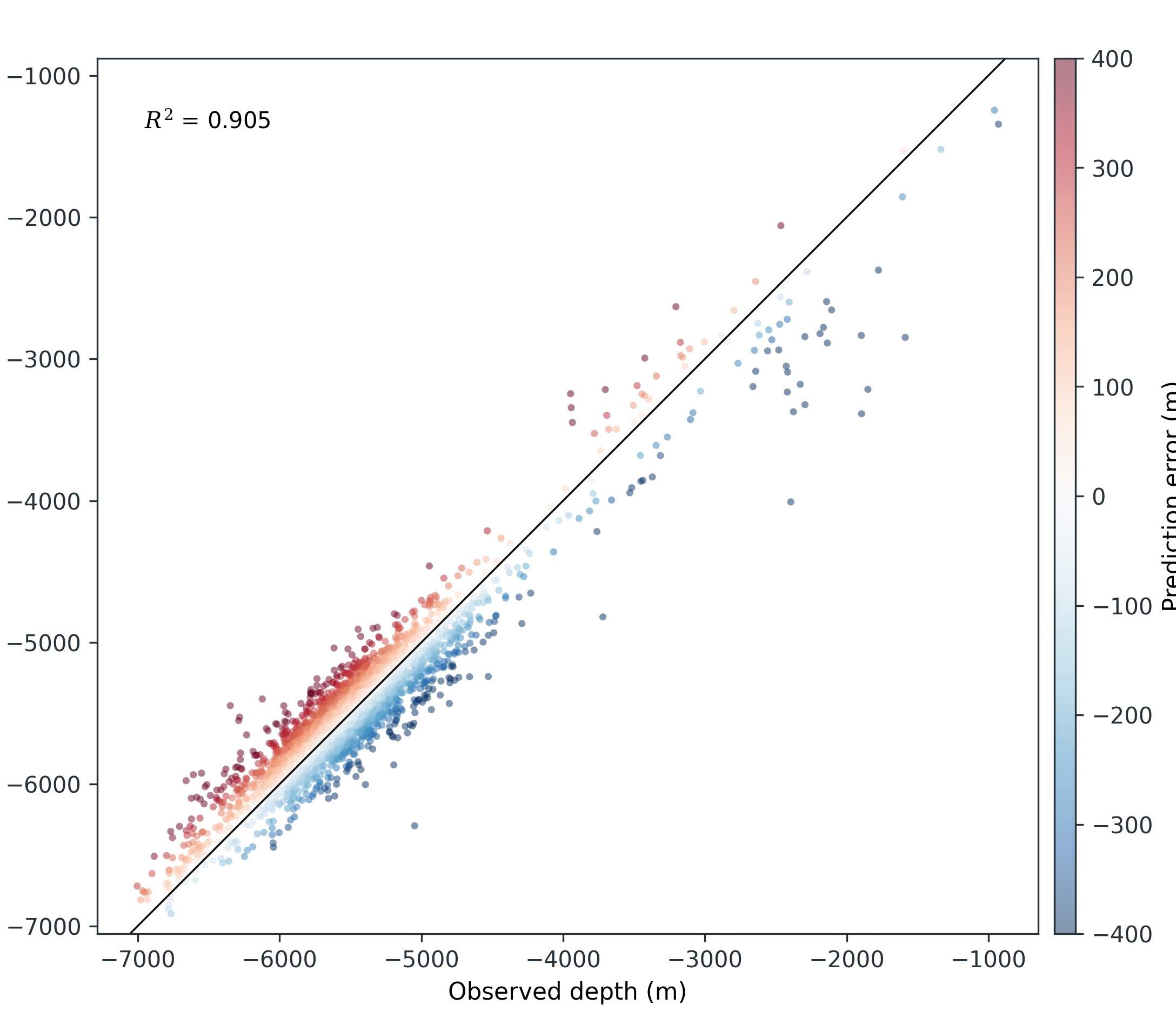}
    \caption{Held-out predictions and observations}
  \end{subfigure}
  \caption{Bathymetric reconstruction in the western Philippine Sea.
  Shading in (a) marks unsurveyed cells. Panels (b) and (c) show the
  full-data median and central 90\% interval width in meters. Panel
  (d) compares cross-validated median predictions with observations.}
  \label{fig:realpanels}
\end{figure}

At held-out surveyed sites, the median predictions agree closely
with observed elevations in Fig.~\ref{fig:realpanels}d, with
$R^2=0.905$ and approximately 85\% of absolute errors within 200~m.
Because the validation folds do not withhold entire regions, these
results do not establish comparable accuracy across large gaps
between survey lines.

The full-data reconstruction shows how NCQDK interpolates across
these gaps. Comparing the soundings in Fig.~\ref{fig:realpanels}a
with the median surface in Fig.~\ref{fig:realpanels}b reveals a
continuous trench in the north linking sections sampled along
separate survey lines. Given the undercoverage in cross-validation,
the width map in Fig.~\ref{fig:realpanels}c is best interpreted as
a measure of relative predictive dispersion. The median width across
the grid is 354~m. Intervals are generally narrower in densely
surveyed areas and wider on sparsely surveyed trench slopes, where
elevation changes sharply over short distances.

\FloatBarrier
\section{Conclusion}
\label{sec:discussion}

NCQDK extends DeepKriging to joint estimation of spatial conditional
quantiles. By modeling a baseline quantile and the spacing between
quantiles separately, the method allows locations with similar
median responses to differ in the spread and asymmetry of their
conditional distributions. Both components use the same adaptive
spatial embedding, and the fitted quantiles remain ordered throughout
the modeled range. Our analysis establishes consistency under spatial
dependence and shows how the size of the embedding affects the balance
between approximation and estimation error. For features in a fixed
Gaussian dictionary, the representation also has an advantage over
one-hidden-layer ReLU networks using raw coordinates. Among the five
methods in the main comparisons, NCQDK achieves the lowest mean test
check loss in both simulations and bathymetric reconstruction.

These results motivate further study of how the spatial patterns
captured by NCQDK evolve over time and generalize across regions.
For spatio-temporal data, incorporating temporal dependence into
the multi-resolution embedding would allow the lower and upper
tails to evolve at different rates while preserving quantile
ordering at each location and time point. Transfer learning could
also help adapt DeepKriging representations learned in data-rich
regions to regions with sparse observations. A central challenge is to identify which features
transfer across regions and which require local adaptation to
reflect differences in spatial dependence and tail behavior.

\section*{Data availability}
The shipborne sounding and marine gravity grids described by
\citet{SandwellEtAl2026} are available from Figshare
\citep{SandwellData2025}:\par
\noindent\url{https://doi.org/10.6084/m9.figshare.30971977.v1}

\section*{Acknowledgments}
This work was supported by the National Natural Science Foundation of
China under Grant 92358303 and Grant 12301377.

\section*{Supplementary Material}
The online Supplementary Material contains the proofs for
Section~\ref{sec:theory}, the Mat\'ern sensitivity analysis and
additional results for the bathymetry application.

\end{document}


\maketitle

Proof headings refer to results in the main paper,
\emph{Non-crossing Quantile DeepKriging for Spatial Prediction}.
We use the notation of the main paper throughout.
Equations and auxiliary lemmas
numbered with the prefix A belong to this supplement.

\appendix

\section{Auxiliary proofs}
\label{app:proofs}

\begin{proof}[Proof of Theorem~3.1]
For any fitted parameter in the class, the definitions of $S_n$
and $E_n$ imply, pathwise,
\[
\begin{aligned}
 J_n(\widehat{\boldsymbol{\theta}}_n)
 &\le \widehat J_n(\widehat{\boldsymbol{\theta}}_n)+S_n\\
 &=\inf_{\boldsymbol{\theta}\in\Theta_n}\widehat J_n(\boldsymbol{\theta})+E_n+S_n\\
 &\le\inf_{\boldsymbol{\theta}\in\Theta_n}J_n(\boldsymbol{\theta})+E_n+2S_n .
\end{aligned}
\]
Subtracting $J_n(\boldsymbol{q}^*)$ proves the result without assuming
that the population infimum is attained.
\end{proof}

\begin{proof}[Proof of Lemma~3.1]
Partition $\mathbb R^d$ into half-open cubes of side
$R_b=(4/c_\beta)\log n$ indexed by $\mathbb Z^d$. Group them by
coordinatewise parity into $m_d=2^d$ families. Distinct cubes in a
family are separated by at least $R_b$. For occupied cube $j$,
denote its index set by $I_j$, its sites by $D_j$, and its observation
vector by $\boldsymbol{V}_j=((\boldsymbol{X}_i,Y_i):i\in I_j)$. Packing disjoint balls of radius
$\rho_{\min}/2$ gives $n_j=|I_j|\le C_{\mathrm{pack}} R_b^d=P$ for $R_b\ge1$.

For each family $F$ containing at least one occupied cube, let $m_F$ be its number of occupied
cubes and order their observation vectors as $\boldsymbol{V}_{j_1},\ldots,\boldsymbol{V}_{j_{m_F}}$.
On an extension of the probability space, couple them to independent
vectors $\boldsymbol{V}'_{j_r}$ with the same respective marginal laws. Specifically,
work backwards from $r=m_F$ to $2$, applying Berbee's lemma
\citep{Berbee1979} to $\boldsymbol{V}_{j_r}$ and the original prefix with fresh
independent randomization at each step. The copy is independent of
the prefix and is a function of that prefix, the current vector and
the fresh randomization. Thus the already constructed suffix remains
independent of the shorter prefix and its next copy; take
$\boldsymbol{V}'_{j_1}=\boldsymbol{V}_{j_1}$. No independence between families is needed.
For the event $\mathcal E_{\mathrm{cpl}}$ that all copies equal their originals,
(A1) and a union bound over families $F$ give
\[
 \Pr(\mathcal E_{\mathrm{cpl}}^c)\le
 \sum_F\sum_{r=2}^{m_F}
 \beta\Bigl(D_{j_r},\bigcup_{h<r}D_{j_h}\Bigr)
 \le C_\beta e^{-c_\beta R_b}
 \sum_F\sum_{h<r}n_{j_h}n_{j_r}
 \le C_\beta n^{-2}.
\]
Here each unordered pair of observations is counted at most once.
The event $\mathcal E_{\mathrm{cpl}}$ does not depend on the network parameter.

For fixed $\boldsymbol{\theta}$, put $Z_i=\widehat j_i(\boldsymbol{\theta})-\E\widehat j_i(\boldsymbol{\theta})$,
$T_j=\sum_{i\in I_j}Z_i$, and evaluate the same function on $\boldsymbol{V}'_j$
to obtain $T'_j$. Since $|\widehat j_i(\boldsymbol{\theta})|\le\bar b$,
$|T'_j|\le2P\bar b$. For distinct sites, centering does not change
covariances, so the bounded-variable covariance inequality applied
to the original losses gives
$|\operatorname{Cov}(Z_i,Z_l)|\le\bar b^2 \omega_{il}$; on the diagonal
$\operatorname{Var}(Z_i)\le\bar b^2$. Hence for each family
\[
 \sum_{j\in F}\operatorname{Var}(T'_j)
 \le\bar b^2\sum_{j\in F}\sum_{i,l\in I_j}\omega_{il}
 \le \bar b^2n^2/n_{\mathrm{eff}}.
\]
Bernstein's inequality for the independent centered copies yields
\[
\begin{aligned}
 \Pr\left(\left|\sum_{j\in F}T'_j\right|>nt/m_d\right)
 &\le 2\exp\left\{-\frac{(nt/m_d)^2}
 {2(\bar b^2n^2/n_{\mathrm{eff}}+2P\bar b\,nt/(3m_d))}\right\}\\
 &\le 2\exp\left\{-\frac{c_1 n_{\mathrm{eff}}t^2}
 {\bar b^2+P\bar b t}\right\},
\end{aligned}
\]
using $n_{\mathrm{eff}}\le n$. On $\mathcal E_{\mathrm{cpl}}$, a deviation exceeding
$t$ forces at least one copied family sum to exceed $nt/m_d$ in
absolute value. Summing the unconditional bounds over families and
adding $\Pr(\mathcal E_{\mathrm{cpl}}^c)$ proves the lemma.
\end{proof}

\begin{proof}[Proof of Lemma~3.2]
We first bound the parameter sensitivity of the two network branches.
Write $\boldsymbol{z}$ for the embedded input, $\delta=\|\boldsymbol{\theta}-\boldsymbol{\theta}'\|_2$,
and $D=D_n$ for the maximum number of affine layers on either branch,
including its output. Let $A=1+R_n$ and
$H_{0,n}=2+\sup_{\boldsymbol{z}\in\mathcal X_{\varphi,n}}\|\boldsymbol{z}\|_2$.
Set $\boldsymbol{h}_0=\boldsymbol{z}$. For either branch,
$\boldsymbol{h}_l$ denotes its activation vector after $l$ layers,
with the scalar output identified with a one-dimensional vector.
The input to a layer is the preceding activation, with the same
level $u\in[0,1]$ appended when needed. Each augmented weight matrix
(including its bias) has operator norm at most $R_n$ and its change
has norm at most $\delta$, by the Frobenius norm bound.
Since ReLU and the identity are nonexpansive,
\[
 2+\|\boldsymbol{h}_l\|_2\le A(2+\|\boldsymbol{h}_{l-1}\|_2),\qquad
 \|\boldsymbol{h}_l-\boldsymbol{h}'_l\|_2\le R_n\|\boldsymbol{h}_{l-1}-\boldsymbol{h}'_{l-1}\|_2+
                 \delta H_{0,n} A^{l-1}.
\]
Starting from the common input, induction bounds the change in
either the baseline or any log slope by $L_b\delta$, where
$L_b=D H_{0,n} A^{D-1}$.

Let $\lambda_j(u)$ be the piecewise linear interpolation weights
at the $U$ quadrature nodes. They are nonnegative and sum to one.
Thus the trapezoidal construction, including partial intervals, gives
\[
\begin{aligned}
 f_{\boldsymbol{\theta},k}(\boldsymbol{z})&=q_{\tau_L}(\boldsymbol{z};\boldsymbol{\theta})+
 \sum_{j=1}^U a_{k,j}^{\mathrm{quad}}e^{\eta_{u_j}(\boldsymbol{z};\boldsymbol{\theta})},\\
 a_{k,j}^{\mathrm{quad}}&=\int_{\tau_L}^{\tau_k}\lambda_j(u)\,du,\quad
 \sum_j a_{k,j}^{\mathrm{quad}}=\tau_k-\tau_L.
\end{aligned}
\]
Since $\tau_1=\tau_L$, (A4) implies
$0\le\sum_j a_{k,j}^{\mathrm{quad}}e^{\eta_{u_j}(\boldsymbol{z};\boldsymbol{\theta})}
=f_{\boldsymbol{\theta},k}(\boldsymbol{z})-f_{\boldsymbol{\theta},1}(\boldsymbol{z})\le2M$.
Using $|e^a-e^b|\le(e^a+e^b)|a-b|$ and applying this bound to both
parameter vectors gives $d_\infty(\boldsymbol{\theta},\boldsymbol{\theta}')\le
(1+4M)L_b\delta$. This choice of $L_{q,n}$ needs no lower bound on
individual weights. The same argument applies to exact integration.

A maximal $\varepsilon/L_{q,n}$-separated subset of $\Theta$ in
Euclidean norm gives an $\varepsilon$-net in $d_\infty$.
Let $N_\varepsilon$ denote the cardinality of this net. Comparing
volumes of disjoint balls of radius $\varepsilon/(2L_{q,n})$ with
the enclosing ball yields
\[
 N_\varepsilon\le(1+2R_nL_{q,n}/\varepsilon)^{p_n}
 \le(1+2R_nL_{q,n}/\varepsilon)^{W_n}.
\]
For any $\boldsymbol{\theta}$ and a net representative $\boldsymbol{\theta}_j$, the unit
Lipschitz bound for the check loss controls the change in both
$\widehat J_n$ and $J_n$ by $\varepsilon$. Consequently
\[
 S_n\le 2\varepsilon+\max_{j\le N_\varepsilon}
 |\widehat J_n(\boldsymbol{\theta}_j)-J_n(\boldsymbol{\theta}_j)|.
\]
Use the single coupling of Lemma~3.1 for the entire deterministic
net. On $\mathcal E_{\mathrm{cpl}}$, all original and copied sums agree simultaneously.
Take the union over net points and families only for the copied sums,
using their unconditional Bernstein bounds, not conditioning on
$\mathcal E_{\mathrm{cpl}}$. This gives
\[
 \Pr(S_n>2\varepsilon+t)\le C_\beta n^{-2}+
 2^{d+1}\exp\left\{\log N_\varepsilon-
 \frac{c_1 n_{\mathrm{eff}}t^2}{\bar b^2+P\bar b\,t}\right\}.
\]
By the packing bound preceding Lemma~3.1, $n_{\mathrm{eff}}\asymp n$.
Take $\varepsilon=t=c_3\sqrt{\mathcal C_n\log n/n_{\mathrm{eff}}}$
with a fixed sufficiently large $c_3$. The growth condition gives
$t\to0$. Since $\mathcal C_n\ge W_n\ge1$ and $n_{\mathrm{eff}}\le n$,
$\log(1/t)\le 2\log n$ eventually. Hence
$\log N_\varepsilon\le\mathcal C_n\{1+\log(1/t)\}
\le4\mathcal C_n\log n$.
Moreover,
\[
 P\bar b\,t
 =O\left(\sqrt{\mathcal C_n\log^{2d+1}n/n}\right)=o(1).
\]
The exponential term therefore tends to zero for
$c_1c_3^2>4\bar b^2$. Continuity in the parameters and compactness give a
countable dense subset over which the same supremum can be taken,
ensuring measurability. A single parameter net controls every level
because the slope branch is shared and the integration weights have
total mass at most one. Thus the proof also applies to deterministic
growing grids, with any architectural growth included in $\mathcal C_n$.
\end{proof}

\begin{proof}[Proof of Corollary~3.1]
The first display is the inequality of
Theorem~3.1 with $\mathcal{A}_{n}$ subtracted from both sides, so
that $J_{n}(\widehat{\boldsymbol{\theta}}_{n})-\inf_{\boldsymbol{\theta}}J_{n}(\boldsymbol{\theta})\le
2S_{n}+E_{n}$, and $S_{n}=o_{p}(1)$ by Lemma~3.2 while
$E_{n}=o_{p}(1)$ by (A6). The remaining displays follow from the same
inequality under the stated approximation condition, since each level-specific excess risk is bounded by
$K$ times the joint excess risk.
\end{proof}

\begin{proof}[Proof of Lemma~3.3]
Fix $k$, $\boldsymbol{x}$ and $\boldsymbol{s}_i$, and condition on
$\boldsymbol{X}(\boldsymbol{s}_i)=\boldsymbol{x}$. Write $\tau=\tau_k$,
$q^*=q_\tau^*(\boldsymbol{x},\boldsymbol{s}_i)$, $u=Y(\boldsymbol{s}_i)-q^*$
and $v=q-q^*$. Let $F$ denote the conditional distribution function
of $Y(\boldsymbol{s}_i)$. By (A5), $F(q^*)=\tau$ and $u\ne0$ almost
surely. Knight's identity \citep{Knight1998} gives
\begin{equation}
 \rho_\tau(u-v)-\rho_\tau(u)
 =v\{\mathbb I(u<0)-\tau\}
 +\int_0^v\{\mathbb I(u\le t)-\mathbb I(u\le0)\}\,dt.
 \label{eq:knight}
\end{equation}
Taking conditional expectations eliminates the linear term and yields
\[
 D(v):=R_\tau(q^*+v\mid \boldsymbol{x},\boldsymbol{s}_i)
       -R_\tau(q^*\mid \boldsymbol{x},\boldsymbol{s}_i)
 =\int_0^v\{F(q^*+t)-F(q^*)\}\,dt.
\]
For $|v|\le\delta_0$, the density bounds in (A5) imply
\[
 \frac{c_0}{2}v^2\le D(v)\le\frac{\bar C}{2}v^2.
\]
For $|v|>\delta_0$, set $\lambda=\delta_0/|v|$. Convexity and
$D(0)=0$ give $D(\lambda v)\le\lambda D(v)$. Applying the local
lower bound at $\lambda v$ yields
$D(v)\ge D(\lambda v)/\lambda\ge c_0\delta_0|v|/2$.
Combining the two cases proves the claim.
\end{proof}

\begin{proof}[Proof of Corollary~3.2]
By Theorem~3.1 and the definition of the joint risk,
\[
\sum_{k=1}^{K}\bigl\{R_{\tau_{k}}(\widehat q_{\tau_{k},n})
-R_{\tau_{k}}(q_{\tau_{k}}^{*})\bigr\}
=
K\,\bigl\{J_{n}(\widehat{\boldsymbol{\theta}}_{n})-J_{n}(\boldsymbol{q}^{*})\bigr\}
\;\le\;
K\,\{\mathcal{A}_{n}+2S_{n}+E_{n}\}.
\]
Lemma~3.3, integrated over the covariate marginal at each
design location, gives for each level
\[
\frac{c_{0}}{2}\,\frac{1}{n}\sum_{i=1}^{n}
\E_{\boldsymbol{X}'_i}
\min\Bigl[v_i^{2},\delta_{0}|v_i|\Bigr]
\;\le\;
R_{\tau_{k}}(\widehat q_{\tau_{k},n})-R_{\tau_{k}}(q_{\tau_{k}}^{*}),
\]
where $v_i=\widehat q_{\tau_k,n}(\boldsymbol{X}'_i,\boldsymbol{s}_i)
-q_{\tau_k}^*(\boldsymbol{X}'_i,\boldsymbol{s}_i)$ and
$\boldsymbol{X}'_i$ is an independent draw from the marginal law
of $\boldsymbol{X}_i$. Since
$v_i^{2}\le\{1+(M+M_{q})/\delta_{0}\}
\min\{v_i^{2},\delta_{0}|v_i|\}$ pointwise,
because on $\{|v_i|\le\delta_{0}\}$ the two terms agree, and on
$\{|v_i|>\delta_{0}\}$ one has
$v_i^{2}\le(M+M_{q})|v_i|=\{(M+M_{q})/\delta_{0}\}\delta_{0}|v_i|$
with $|v_i|\le M+M_{q}$ by (A4), summing
over levels and dividing by $K$ gives the first claim with
$C=2\{1+(M+M_{q})/\delta_{0}\}/c_{0}$.
For fixed $K$, each squared norm is bounded by $K$ times their
average. The latter tends to zero in probability because $\mathcal{A}_n\to0$,
$S_n=o_p(1)$ by Lemma~3.2 and $E_n=o_p(1)$ by (A6).
\end{proof}

\begin{proof}[Proof of Proposition~3.1]
Put $\boldsymbol{y}=(\boldsymbol{x}^{\mathsf T},T_n(\boldsymbol{s})^{\mathsf T})^{\mathsf T}$, $h_k=\tau_{k+1}-\tau_k$ and
$d_k(\boldsymbol{y})=Q_{k+1}^*(\boldsymbol{y})-Q_k^*(\boldsymbol{y})$ and $I=[\tau_L,\tau_U]$.
At each site, for almost every covariate value, (A5) implies
$d_k\ge\min(\delta_0,h_k/\bar C)$: if the gap is below $\delta_0$,
integrating the density across it gives $h_k\le\bar C d_k$.
On the entire fixed compact domain the assumed continuous, strictly
ordered extensions give $\min_{\boldsymbol{y},k}d_k(\boldsymbol{y})/h_k>0$. Choose $b$ strictly
between zero and this minimum. For each adjacent pair choose a
continuous nonnegative bump $p_k$ supported inside
$(\tau_k,\tau_{k+1})$ with integral one. Then
\[
 a(\boldsymbol{y},u)=b+\sum_{k=1}^{K-1}\{d_k(\boldsymbol{y})-bh_k\}p_k(u)
\]
is continuous, bounded below by $b$, and integrates to $d_k(\boldsymbol{y})$ on
each interval. Thus $Q_1^*$ and $\log a$ recover the target values at
all training levels.

For joint approximants with baseline and log-slope errors at most
$\epsilon_n\to0$, the exponential is Lipschitz on a common bounded
range. The resulting integral error is $O(\epsilon_n)$. For numerical
integration, let $h_{U,n}$ be the maximal quadrature spacing. Linear
interpolation of approximated nodal slopes differs from $a$ by at
most $C\epsilon_n+\omega_a(h_{U,n})$, where $\omega_a$ is the uniform
modulus of continuity in $u$. This also bounds the accumulated error
on any partial interval since $|I|\le1$. Hence all fitted candidate
levels converge uniformly. By the unit Lipschitz property of the
check loss, $\mathcal{A}_n\to0$. The per-level inequality follows
by taking infima in the deterministic joint-to-level bound.

To construct these approximants, fix a tolerance and approximate
$Q_1^*(\boldsymbol{y})$ and $\log a(\boldsymbol{y},u)$ by finite one-hidden-layer ReLU networks.
For completeness, polynomials are dense on each fixed compact domain
by Stone--Weierstrass. By polarization, a polynomial is a finite sum
of powers of linear forms and a constant. Each power can be uniformly
approximated on the relevant bounded interval by a linear spline,
which is an affine function plus a finite sum of ReLU hinges.
This gives the requisite special case of universal approximation
without a growing-dimensional density argument. A shared trunk can carry the
positive and negative parts of $\boldsymbol{y}$ by identity paths alongside the
baseline subnetwork; the slope branch takes these features and $u$.
The second shared layer copies nonnegative units of the first.
This requires at least one nonlinear hidden layer in the slope branch.
Zero weights on the extra basis inputs and unused units embed each
fixed construction into all sufficiently large networks without
increasing its parameter norm. The margin $M-M_q>0$ ensures that
sufficiently accurate approximants obey (A4), also with refining
quadrature. Letting the tolerance decrease along a diagonal sequence
proves the asserted joint approximation property. In the example,
any fixed weight norm is eventually below $n^\gamma$. Since $D_n$ is
bounded and $H_{0,n}$ and $R_n$ grow at most polynomially, the
logarithmic factor in $\mathcal C_n$ is $O(\log n)$. With
$W_n=O(n^{2\gamma})$ the required growth follows from
$2\gamma<1$. This is a capacity argument, not a guarantee that
a particular optimization algorithm finds these approximants.
\end{proof}

\begin{proof}[Proof of Corollary~3.3]
Set $r_n=\sqrt{\mathcal C_n\log n/n_{\mathrm{eff}}}$.
Lemma~3.2 and (A6) imply $2S_n+E_n=O_p(r_n)$.
Theorem~3.1 therefore bounds the joint excess risk by
$\mathcal{A}_n+O_p(r_n)$. Each level-specific excess risk is at most
$K$ times the joint excess risk. Similarly, the largest squared error
is at most $K$ times the average in Corollary~3.2. Since $K$ is
fixed, all three quantities are $O_p(\mathcal{A}_n+r_n)$.
\end{proof}

\begin{proof}[Proof of Theorem~3.2]
Write $e_\tau=\widehat q_{\tau,n}-q_\tau^*$ and
$\mathcal H_n=\sum_{k=1}^{K_n}\|e_{\tau_k}\|_{n,\tau_k}^2$.
The deterministic oracle inequality of Theorem~3.1 applies to the
average loss on each grid. The curvature argument of Corollary~3.2
uses only the common bounds in (A4)--(A5), so
\[
 \mathcal H_n\le C K_n(\mathcal{A}_n+2S_n+E_n)
      =O_p\{K_n(\mathcal{A}_n+r_n)\},
\]
where $C$ is independent of $K_n$. The last step uses Lemma~3.2 on the growing grid and (A6), not the fixed-level result
of Corollary~3.3.

For $\tau_j\le\tau\le\tau_{j+1}$, monotonicity of the fitted and
target curves gives, pointwise in the location and covariates,
\[
 e_{\tau_j}-L^*\Delta_n\le e_\tau
 \le e_{\tau_{j+1}}+L^*\Delta_n.
\]
Thus $|e_\tau|^2\le 2\sum_{k=1}^{K_n}|e_{\tau_k}|^2+
2(L^*)^2\Delta_n^2$. Averaging over covariates and sites and then
taking the supremum over $I$ gives the bound
$2\mathcal H_n+2(L^*)^2\Delta_n^2$, proving the claim.
\end{proof}

\begin{proof}[Proof of Corollary~3.4]
For either endpoint $\tau$, write $e_\tau$ for its fitted error.
For fixed $K$, Corollary~3.3 gives
$\|e_\tau\|_{n,\tau}^2=O_p(\mathcal{A}_n+r_n)$.
For growing $K_n$, the bound on $\mathcal H_n$ in the preceding proof gives
$\|e_\tau\|_{n,\tau}^2=O_p\{K_n(\mathcal{A}_n+r_n)\}$ before any
interpolation argument is used.

Hold the fitted functions fixed. By (A5), the true interval has
conditional probability $\tau_U-\tau_L$ at each site and covariate
value. Moving an endpoint by $e_\tau$ changes the probability by
at most $\bar C|e_\tau|$ if $|e_\tau|\le\delta_0$, and otherwise by
at most $1\le |e_\tau|/\delta_0$. Hence, with
$D=\max(\bar C,1/\delta_0)$, the triangle and Cauchy--Schwarz
inequalities yield
\[
 \frac1n\sum_{i=1}^n\E_{\boldsymbol{X}'_i}
 |p_i(\boldsymbol{X}'_i)-(\tau_U-\tau_L)|
 \le D\bigl(\|e_{\tau_L}\|_{n,\tau_L}
           +\|e_{\tau_U}\|_{n,\tau_U}\bigr).
\]
Substituting the two endpoint bounds proves the result.
\end{proof}

\begin{lemma}
\label{lem:joint-head}
Suppose a candidate network approximates the target baseline and
log slope uniformly to within $\varepsilon_q$ and $\varepsilon_\eta$,
respectively. Let $M_\eta=\sup_{\boldsymbol{x},\boldsymbol{s},u}\eta_u^*(\boldsymbol{x},\boldsymbol{s})<\infty$.
If the uniform quadrature error is at most $\mathcal E_{U,n}$, its
reconstructed quantiles $\widetilde q_\tau$ satisfy
\[
 \sup_{\tau\in I}\|\widetilde q_\tau-q_\tau^*\|_\infty
 \le \varepsilon_q+(\tau_U-\tau_L)
 e^{M_\eta+\varepsilon_\eta}\varepsilon_\eta+\mathcal E_{U,n}.
\]
\end{lemma}
\begin{proof}
By the mean value theorem, the difference between the two
exponentiated log slopes is bounded by
$e^{M_\eta+\varepsilon_\eta}\varepsilon_\eta$ pointwise.
Integrating from $\tau_L$ to $\tau$ and adding the baseline and
quadrature errors gives the result.
\end{proof}

\begin{proof}[Proof of Theorem~3.3]
Fix the single admissible parameter $\boldsymbol{\theta}_n^\circ$ in (A7).
By the triangle inequality, at the baseline and uniformly over
the log-slope levels, the branch errors relative to the true
functions are bounded by $d_n=\varepsilon_{f,n}+a_n$. Put
$b_n=d_n+\mathcal E_{U,n}$ and
$C=1+(\tau_U-\tau_L)\exp(M_\eta+1)$.
For $b_n\le b_0=\min(1,\delta_0/C)$, Lemma~\ref{lem:joint-head}
gives a uniform quantile error at most $Cb_n\le\delta_0$.
The upper curvature bound in the proof of Lemma~3.3, integrated
over each covariate marginal and averaged over sites, gives
\[
 R_{\tau_k}(f_{\boldsymbol{\theta}_n^\circ,k})-R_{\tau_k}(q_{\tau_k}^*)
 \le \tfrac12\bar C C^2 b_n^2 .
\]
For $b_n>b_0$, unit Lipschitz continuity and (A4) instead bound
the same difference by $M+M_q\le (M+M_q)b_n^2/b_0^2$.
Both bounds hold for the same parameter at all training levels.
Averaging before taking the infimum and using
$b_n^2\le3(\varepsilon_{f,n}^2+a_n^2+\mathcal E_{U,n}^2)$ yields
\[
 0\le\mathcal A_n\le J_n(\boldsymbol{\theta}_n^\circ)-J_n(\boldsymbol{q}^*)
 \le C'(\varepsilon_{f,n}^2+a_n^2+\mathcal E_{U,n}^2).
\]
Apply Corollary~3.3 for fixed $K$ and substitute the polynomial
bound only when it is available. With the uniform hypotheses of
Theorem~3.2 the same argument applies to the current growing grid.
\end{proof}

\paragraph{Compatibility example for Theorem~3.3.}
Take $\Omega=[0,1]^d$, fixed $K$, and two Gaussian mixtures
\[
 g_j(\boldsymbol{t})=\int_\Omega e^{-\|\boldsymbol{t}-\boldsymbol{c}\|^2/(2\ell^2)}\,d\mu_j(\boldsymbol{c}),
 \qquad \|\mu_j\|_{\mathrm{TV}}\le G,\quad j\in\{\mathrm b,\mathrm s\},
\]
where $\mathrm b$ and $\mathrm s$ label the baseline and log slope,
respectively, and $\|\cdot\|_{\mathrm{TV}}$ denotes the total variation
norm. Use finite signed measures and fixed $\ell>0$. On a separated design
as in (A1), take constant covariates and independent standard
uniform variables $V_i$, and set
\[
 Y_i=g_{\mathrm b}(\boldsymbol{t}_i)+e^{g_{\mathrm s}(\boldsymbol{t}_i)}(V_i-\tau_L),\qquad \boldsymbol{t}_i=T_n(\boldsymbol{s}_i).
\]
The independent field can be extended to all other sites with
independent bounded observations. This gives (A1)--(A2). The
baseline is $g_{\mathrm b}$ and the log slope is $g_{\mathrm s}$ at every level.
All target quantiles are bounded by $G+e^G$. Within distance
$\delta_0=e^{-G}\min(\tau_L,1-\tau_U)/2$ of each target on $I$,
the density is between $e^{-G}$ and $e^G$, verifying (A5).

Suppose the actual centers have fill distance
$h_B=\sup_{\boldsymbol{t}\in\Omega}\min_{k\le B}\|\boldsymbol{t}-\boldsymbol{c}_k\|=O(B^{-1/d})$.
Assign each point to a nearest center, breaking ties by index,
and let $w_{jk}$ be the $\mu_j$-mass of the cell of center $k$.
Writing $\boldsymbol{w}_j=(w_{j1},\ldots,w_{jB})^{\mathsf T}$ gives
$\|\boldsymbol{w}_j\|_1\le G$. The kernel derivative in the center variable
has norm at most $1/(\ell\sqrt e)$, so
\[
 \max_{j\in\{\mathrm b,\mathrm s\}}\|g_j-\boldsymbol{w}_j^{\mathsf T}\boldsymbol{\varphi}_n\|_\infty
 \le Gh_B/(\ell\sqrt e).
\]
This direct discretization does not require a kernel interpolation
bound \citep{NarcowichWardWendland2003}. The fill condition is
additional, not a consequence of arbitrary $K$-means fits. For
example, take $n=2^{md}$ unit-spaced lattice sites rescaled to the
cell centers of a dyadic grid in $\Omega$. At a coarser dyadic
resolution with $2^{kd}$ cells, $k<m$, the cell centroids form a
fixed point of Lloyd's iteration: nearest-center assignment recovers
the cells and averaging recovers the centroids. Pooling this and a
fixed number of coarser resolutions gives $B\asymp2^{kd}$ and
$h_B=O(2^{-k})$.

In (A7), set the covariate terms to zero and identify
$g_0=g_{\mathrm b}$, $\boldsymbol{w}_0=\boldsymbol{w}_{\mathrm b}$ and
$g_u=g_{\mathrm s}$, $\boldsymbol{w}_u=\boldsymbol{w}_{\mathrm s}$
for every $u\in I$. Four first-layer ReLU units compute the positive
and negative parts of $\boldsymbol{w}_j^{\mathsf T}\boldsymbol{\varphi}_n$ for $j\in\{\mathrm b,\mathrm s\}$.
A second layer copies them; subtracting the appropriate pair gives
the baseline and, through a copy layer ignoring $u$, the log slope.
Thus $\varepsilon_{f,n}=0$ and the trapezoidal rule is exact for
the constant-in-level slope, so $\mathcal E_{U,n}=0$.
Both linear combinations are bounded by $G$, so the reconstructed
quantiles obey (A4) with any $M>G+e^G$. The parameter norms are
bounded independently of $B$ by the coefficient bounds and fixed
copy weights. Intersect a sufficiently large fixed closed parameter
ball with the output restriction in (A4). This gives a nonempty
compact class as in (A3); selecting the first point of a countable dense
subset within $n^{-1}$ of the empirical infimum gives a measurable
fit satisfying (A6) by continuity.

With fixed widths, $W_n\asymp B$ and $H_{0,n}\asymp\sqrt B$ since
the Gaussian kernel is bounded below on $\Omega\times\Omega$.
Thus $\mathcal C_n\asymp B\log B$ for the stated Lipschitz bound.
Choosing the finest dyadic resolution so that
$B\asymp\{n/(\log n)^2\}^{d/(4+d)}$ satisfies
$\mathcal C_n\log^{2d+1}n=o(n)$ and yields squared error
$O_p(\{(\log n)^2/n\}^{2/(4+d)})$. This verifies the balance
for $\beta_{\mathrm{app}}=1$ without assuming that a fixed-width network realizes
arbitrary level-dependent coefficients.

\begin{proof}[Proof of Theorem~3.4]
For part (i), the linear output with weights $\boldsymbol{w}$ reproduces the
defining sum for every element of $\mathcal G(\ell,C_B)$.
For part (ii), consider the box
$\mathcal{Q}_{\boldsymbol{c}}=\{\boldsymbol{c}+\boldsymbol{u}:\|\boldsymbol{u}\|_{\infty}
\le\ell/2\}$ of side $\ell$ centered at $\boldsymbol{c}$, which is contained in
$\Omega$ by the distance condition $\ell\le2\delta/\sqrt{d}$ of the
theorem. On each segment inside
$\mathcal{Q}_{\boldsymbol{c}}$ parallel to the first coordinate axis, writing
$\boldsymbol{s}=\boldsymbol{c}+(t,\boldsymbol{z}^{\mathsf T})^{\mathsf T}$, the
restriction of $\kappa_{\ell,\boldsymbol{c}}$ is
$w\,e^{-t^{2}/(2\ell^{2})}$ with the transverse factor
$w=e^{-\|\boldsymbol{z}\|^{2}/(2\ell^{2})}$, which satisfies
$w\ge e^{-(d-1)/8}$ for $\|\boldsymbol{z}\|_{\infty}\le\ell/2$; the
one-dimensional profile $f(t)= e^{-t^{2}/(2\ell^{2})}$ has second
derivative satisfying
$-f''(t)=\frac{1-t^{2}/\ell^{2}}{\ell^{2}}e^{-t^{2}/(2\ell^{2})}
\ge c_{0}/\ell^{2}$ for $|t|\le\ell/2$ with
$c_{0}=\frac{3}{4}e^{-1/8}$, so that $-\kappa_{\ell,\boldsymbol{c}}$ is convex with
curvature at least $w c_{0}/\ell^{2}$ on that segment. The restriction
of $\widehat g$ to the
line is piecewise linear with at most $W+1$ pieces (each ReLU
hyperplane crosses the line at most once). For a $C^{2}$ convex
function with $f''\ge\kappa$ on an interval of length $L_0$, any
$m$-piece linear approximation has $L^{2}$ error at least
$c_{1}\kappa\,L_0^{5/2}/m^{2}$ on that interval. Indeed, on each affine piece $[a,a+h]$, test the
residual against $\psi''$ for $\psi(t)=(t-a)^2(a+h-t)^2$.
Two integrations by parts give an inner product at least
$\kappa\int\psi=\kappa h^5/30$, while
$\|\psi''\|_2=C h^{5/2}$. Cauchy--Schwarz and
$\sum_j h_j^5\ge L_0^5/m^4$ give the claimed bound.
Applying this to
$-\kappa_{\ell,\boldsymbol{c}}$ on each segment of the parallel family gives the
one-dimensional bound
$c_{2}\,w\,\ell^{1/2}(W+1)^{-2}\ge
c_{2}\,e^{-(d-1)/8}\,\ell^{1/2}(W+1)^{-2}$
on every such segment, the transverse factor being bounded below
uniformly in the offset. Integrating over
the family of parallel segments, whose transversal directions carry
measure of order $\ell^{d-1}$, by Fubini gives
$\|\widehat g-\kappa_{\ell,\boldsymbol{c}}\|_{L^{2}(\Omega)}^{2}
\ge c_{3}\,\ell^{d-1}\cdot\ell\,(W+1)^{-4}
=c_{3}\,\ell^{d}(W+1)^{-4}$, which is the displayed
lower bound; solving
$c_*\,\ell^{d/2}(W+1)^{-2}\le\varepsilon$ for $W+1$ gives the stated
budget requirement.
\end{proof}

\clearpage
\section{Sensitivity to spatial smoothness}
\label{app:matern}
\renewcommand{\thetable}{\thesection.\arabic{table}}
\setcounter{table}{0}

We repeat the one-dimensional simulation in Scenario~1 of the main
paper with a Mat\'ern spatial process in place of the exponential
covariance model. We vary the smoothness parameter
$\nu\in\{0.5,1.5,2.5\}$ and correlation length
$\rho\in\{0.05,0.1,0.2\}$, holding $n=2000$ and $\sigma^2=0.1$
fixed.
We use the same five methods, training and test split, and 100
replications per configuration as in the main experiment.

Tab.~\ref{tab:p2_matern} reports median prediction results.
NCQDK has the lowest mean loss in each row. At $\rho=0.1$, for
example, its loss decreases from 0.395 to 0.350 as $\nu$ increases
from 0.5 to 2.5. The loss also decreases with correlation length at
each fixed smoothness. These comparisons describe finite-sample
sensitivity, not a test of the approximation rate in Theorem~3.3:
the approximation exponent $\beta_{\mathrm{app}}$ in Theorem~3.3 need not equal the Mat\'ern parameter
$\nu$.

\begin{table}[htbp]
  \centering
  \footnotesize
  \setlength{\tabcolsep}{4pt}
  \caption{Mean test check loss (standard deviation) at $\tau=0.5$ over 100 replications of the Mat\'ern experiment. Bold indicates the lowest mean in each row.}
  \label{tab:p2_matern}
  \begin{tabular}{lccccc@{\hspace{0.8em}}c}
    \toprule
    $\rho$ & $\nu$ & QK & QK-s & QR-NN & QR-NN-s & \textbf{NCQDK} \\
    \midrule
    0.05 & 0.5 & 0.539 (0.02) & 0.466 (0.02) & 0.495 (0.02) & 0.475 (0.03) & \textbf{0.419 (0.02)} \\
     & 1.5 & 0.540 (0.02) & 0.436 (0.02) & 0.498 (0.02) & 0.477 (0.03) & \textbf{0.385 (0.02)} \\
     & 2.5 & 0.544 (0.02) & 0.431 (0.02) & 0.501 (0.02) & 0.470 (0.04) & \textbf{0.375 (0.02)} \\
    0.1 & 0.5 & 0.540 (0.02) & 0.452 (0.02) & 0.497 (0.02) & 0.453 (0.04) & \textbf{0.395 (0.02)} \\
     & 1.5 & 0.542 (0.02) & 0.425 (0.01) & 0.499 (0.02) & 0.434 (0.05) & \textbf{0.357 (0.02)} \\
     & 2.5 & 0.538 (0.02) & 0.420 (0.01) & 0.498 (0.02) & 0.426 (0.06) & \textbf{0.350 (0.02)} \\
    0.2 & 0.5 & 0.543 (0.02) & 0.447 (0.02) & 0.498 (0.02) & 0.435 (0.05) & \textbf{0.380 (0.02)} \\
     & 1.5 & 0.544 (0.02) & 0.417 (0.01) & 0.500 (0.02) & 0.399 (0.06) & \textbf{0.345 (0.02)} \\
     & 2.5 & 0.543 (0.02) & 0.414 (0.01) & 0.503 (0.02) & 0.378 (0.07) & \textbf{0.339 (0.01)} \\
    \bottomrule
  \end{tabular}
\end{table}

\clearpage
\section{Additional results for the bathymetry application}
\label{app:bathymetry}
\setcounter{table}{0}

We use the same five cross-validation folds as in the main application.
Each fold contains 4,000 training cells and 1,000 test cells.

\paragraph{Training duration and basis construction.}
Tab.~\ref{tab:bathy-training} compares the joint network with
separately fitted quantile networks. After 50 epochs, the joint
network improves on the separate fits only at the median. Extending
joint training to 250 epochs reduces the loss at every level.
The two 250-epoch totals count epochs across networks and do not
imply identical computing times.

\begin{table}[htbp]
\centering
\footnotesize
\caption{Mean held-out check loss (m) by training configuration.
The separate fits use 50 epochs per quantile.}
\label{tab:bathy-training}
\begin{tabular}{lrrrrr}
\toprule
Fit & $0.05$ & $0.10$ & $0.50$ & $0.90$ & $0.95$\\
\midrule
Separate fits & 14.82 & 24.53 & 56.60 & 26.96 & 16.66\\
Joint, 50 epochs & 16.70 & 26.68 & 56.21 & 27.78 & 17.35\\
Joint, 250 epochs & 14.23 & 23.19 & 50.03 & 25.03 & 16.83\\
\bottomrule
\end{tabular}
\end{table}

At 50 epochs, the regular-grid Wendland construction yields roughly
three times the check loss of the $K$-means Gaussian construction.
This comparison changes both the kernel and the placement of centers.

\paragraph{GP subsample size.}
Tab.~\ref{tab:bathy-gp} shows that increasing the QK subsample size
reduces both median check loss and average interval width.
Even at 1,000 cells, the median loss remains above the 50.03~m
achieved by NCQDK. Width alone does not establish interval calibration.

\begin{table}[htbp]
\centering
\footnotesize
\caption{Sensitivity of QK to subsample size. Width refers to the
nominal 90\% prediction interval.}
\label{tab:bathy-gp}
\begin{tabular}{rrr}
\toprule
Training cells & Check loss at $\tau=0.5$ (m) & Mean width (m)\\
\midrule
200 & 98.41 & 824.4\\
500 & 90.68 & 789.6\\
1,000 & 86.86 & 760.3\\
\bottomrule
\end{tabular}
\end{table}

\paragraph{Computing time.}
On a laptop CPU, a single 50-epoch quantile fit took approximately
8.0~s per fold for the separate spatial network and 2.5~s for each
QR-NN variant. QK took at most 0.2~s. The joint network evaluated all
five levels in one pass at about 1.3 times the single-level cost.
This per-pass comparison is distinct from the total training time
under the different epoch schedules.

\paragraph{Median prediction errors.}
Across held-out cells, the signed errors had mean 9~m, median 14~m
and standard deviation 160~m. Absolute errors were within 100~m for
58\% of cells and within 200~m for 85\%.